\documentclass[11pt,letterpaper]{article}

\usepackage[T1]{fontenc}
\usepackage[utf8]{inputenc}
\usepackage{lmodern}

\usepackage{amsmath,amsfonts,amssymb,amsthm}
\usepackage{mathtools}

\usepackage[margin=1in]{geometry}
\usepackage{setspace}
\usepackage{authblk}
\usepackage{lineno}
\usepackage{enumitem}

\usepackage{cite}
\usepackage{xcolor}

\definecolor{refblue}{RGB}{0,0,128}

\usepackage[
colorlinks=true,
citecolor=refblue,
linkcolor=black,
urlcolor=refblue
]{hyperref}

\allowdisplaybreaks

\numberwithin{equation}{section}

\newtheorem{theorem}{Theorem}[section]

\newtheorem{lemma}[theorem]{Lemma}

\newtheorem{proposition}[theorem]{Proposition}

\title{\bfseries Rough Oscillatory Singular Integrals}
\author{Laith Hawawsheh, Ahmad Al-Salman and Yibiao Pan}
\date{}
\begin{document}
	\maketitle
	\begin{abstract}
		Let $P$ be a real polynomial on $\mathbb{R}^{n}\times \mathbb{R}^{n}$, let $%
		\Omega \in L\log L$ have mean zero, and let $h$ be a radial function
		satisfying only the averaged integrability condition $\sup_{R>0}R^{-1}%
		\int_{0}^{R}|h(t)|^{\gamma }\,dt<\infty $ for some $\gamma >1$. We provide a
		complete solution of the $L^{p}(\mathbb{R}^{n})$ boundedness problem for the
		oscillatory singular integral 
		\begin{equation*}
			T_{P,\Omega ,h}f(x)=\int_{\mathbb{R}^{n}}e^{iP(x,y)}\,\frac{h(|x-y|)\,\Omega
				(x-y)}{|x-y|^{n}}\,f(y)\,dy
		\end{equation*}%
		for all $1<p<\infty $, with a bound independent of the coefficients of $P$
		but possibly depending on its degree.
	\end{abstract}
	
	
	\medskip
	
	
	\medskip
	
	\section{Introduction and statement of the main result}
	\label{sec:1}
	
	The main objective of this paper is to investigate the $L^{p}$ boundedness
	of oscillatory singular integral operators of Ricci--Stein type with
	homogeneous rough kernels modulated by rough radial functions. The study of
	oscillatory singular integral operators is motivated by their close
	connection with several important areas of analysis, including harmonic
	analysis on  Lie groups, singular Radon transforms, and boundary
	value problems in several complex variables. A detailed account of these operators and the results established
	in this setting can be found in~\cite{AlQassemChengPan2014,AlSalman2004,AlSalmanGrafakos,CZ2,JL,luza,Ma,P91,PA2022,phong,phongsing,
		RicciStein1986,RicciStein1987},
	among others.
	
	Let $n\geq 2$, and let $\mathbb{S}^{n-1}$ denote the unit sphere in
	$\mathbb{R}^{n}$, equipped with normalized surface measure $d\sigma$. Let
	$\Omega\in L^{1}(\mathbb{S}^{n-1})$ be a homogeneous function of degree $0$
	that satisfies the cancellation condition
	\begin{equation}
		\int_{\mathbb{S}^{n-1}}\Omega(\theta)\,d\sigma(\theta)=0.
		\label{eq:1.1}
	\end{equation}
	
	For each positive integer $d$, let
	$\mathcal{P}_d$ denote the space of all
	real-valued polynomials on
	$\mathbb{R}^n\times\mathbb{R}^n$
	of total degree at most $d$.
	For $P\in\mathcal{P}_d$
	and a measurable function $h:[0,\infty)\rightarrow\mathbb{C}$,
	we consider the oscillatory singular integral operator $T_{P,\Omega,h}$
	defined by
	\begin{equation}
		T_{P,\Omega,h}f(x)
		=\operatorname{p.v.}\int_{\mathbb{R}^{n}}
		e^{iP(x,y)}
		\frac{\Omega(x-y)}{|x-y|^{n}}
		h(|x-y|)f(y)\,dy,
		\label{eq:1.5}
	\end{equation}
	initially defined for $f\in\mathcal{S}(\mathbb{R}^{n})$, where
	$\mathcal{S}(\mathbb{R}^{n})$ denotes the Schwartz space.
	
	It is clear that when $P\equiv 0$ and $h\equiv 1$, the corresponding
	operator reduces to the classical Calder\'{o}n--Zygmund singular integral
	operators~\cite{CZ1,CZ2}. In~\cite{RicciStein1987}, Ricci and Stein
	proved that the operator $T_{P,\Omega,1}$ is bounded on $L^{p}$ for all
	$1<p<\infty$ provided that $\Omega$ is in
	$\mathcal{C}^{1}(\mathbb{S}^{n-1})$. Subsequently, Lu and Zhang
	in~\cite{luza} showed that the operator $T_{P,\Omega,h}$ remains bounded
	on $L^{p}$ for all $1<p<\infty$ if the condition
	$\Omega\in\mathcal{C}^{1}(\mathbb{S}^{n-1})$ is replaced
	by the weaker assumption $\Omega\in L^{q}(\mathbb{S}^{n-1})$
	for some $q>1$, provided that  $h$ is a function of bounded
	variation. The $L^{p}$ boundedness result of Lu and Zhang was subsequently
	proved by Jiang and Lu~\cite{JL} under the weaker assumption that
	$\Omega\in L\log L(\mathbb{S}^{n-1})$.
	
	However, the question of whether the $L^{p}$ boundedness of the operator
	$T_{P,\Omega,h}$ continues to hold when the radial factor $h$ is allowed
	to be rough has long been of interest. In the convolution case, that is,
	when $P(x,y)=Q(x-y)$, where $Q$ is a real-valued polynomial on
	$\mathbb{R}^{n}$, several $L^{p}$ boundedness results for $T_{P,\Omega,h}$
	can be deduced from the corresponding results for singular integral
	operators along polynomial mappings. We refer the reader
	to~\cite{AlSalmanPan2002,FanPan1997} for results in this direction.
	A significant development in the study of the $L^{p}$ boundedness of
	the general operator $T_{P,\Omega,h}$ with rough radial factors $h$
	satisfying the condition
	\begin{equation}
		\|h\|_{\Delta_{\gamma}}
		=\sup_{R>0}
		\left(\frac{1}{R}\int_{0}^{R}|h(r)|^{\gamma}\,dr
		\right)^{1/\gamma}<\infty
		\label{eq:1.3}
	\end{equation}
	for some $\gamma>1$ was recently achieved by Al-Salman and Grafakos in
	their technically involved work~\cite{AlSalmanGrafakos}, in which they
	established several $L^{p}$ boundedness results for a broad class
	of truncated oscillatory singular integral operators. Furthermore, they
	identified a nontrivial class of nonconvolution operators of the
	form~\eqref{eq:1.5} that are bounded on $L^{p}$ for all $1<p<\infty$,
	provided that $\Omega\in L\log L(\mathbb{S}^{n-1})$ and
	$h\in L^{\infty}(\mathbb{R})$. A key ingredient in the approach developed
	by Al-Salman and Grafakos was the establishment of an alternative to
	the classical van der Corput lemma, which enabled them to overcome the
	difficulties arising from the lack of radial regularity in deriving
	the required oscillatory integral estimates.
	
	In this paper, we address the $L^{p}$ boundedness of the operator
	$T_{P,\Omega,h}$ defined in~\eqref{eq:1.5} in its full generality.
	We establish its boundedness on $L^{p}$ for all $1<p<\infty$ under the
	assumption that $\Omega\in L\log L(\mathbb{S}^{n-1})$ and $h$ satisfies
	condition~\eqref{eq:1.3}. More precisely, we prove the following theorem.
	
	\begin{theorem}
		\label{thm:1.1}
		Let $n\geq 2$, $d\geq 1$, $1<p<\infty$, and $1<\gamma<\infty$.
		Suppose that $\Omega\in L\log L(\mathbb{S}^{n-1})$ satisfies
		\eqref{eq:1.1}, $P\in\mathcal{P}_d$, and  $h\in\Delta_{\gamma}$. Then, there exists
		a constant $C_{n,d,p,\gamma}>0$ such that
		\begin{equation}
			\|T_{P,\Omega,h}f\|_{L^{p}(\mathbb{R}^{n})}
			\leq C_{n,d,p,\gamma}
			\bigl(1+\|\Omega\|_{L\log L(\mathbb{S}^{n-1})}\bigr)
			\|h\|_{\Delta_{\gamma}}
			\|f\|_{L^{p}(\mathbb{R}^{n})}
			\label{eq:1.6}
		\end{equation}
		for every $f\in L^{p}(\mathbb{R}^{n})$.
		The constant $C_{n,d,p,\gamma}$ depends only on $n$, $d$, $p$,
		and $\gamma$ and is independent of all coefficients of $P$.
	\end{theorem}
	
	Theorem~\ref{thm:1.1} provides a complete solution of the $L^{p}$
	boundedness problem for the general operator $T_{P,\Omega,h}$ under
	the stated assumptions. This result is consistent with the earlier
	results obtained in the convolution setting
	in~\cite{AlSalmanPan2002,FanPan1997}, as well as with the recent results
	of Al-Salman and Grafakos in~\cite{AlSalmanGrafakos}. Our approach
	relies on an algebraic reduction of the polynomial phase using the
	differential operators
	$\mathcal{D}_{ijk}=\partial_{x_i}\partial_{y_j}
	(\partial_{x_k}+\partial_{y_k})$,
	which allows us to separate the genuinely nonconvolution part of the
	phase from those terms that can be eliminated by modulation or absorbed
	into a convolution polynomial. To overcome the lack of radial regularity,
	we employ a multilinear oscillatory integral estimate, which yields
	quantitative decay for the annular operators, with the dependence on the
	radial factor expressed solely through its $\Delta_{\gamma}$ norm.
	The proof of our main result involves an induction on the degree of the
	nonconvolution part of the phase, allowing an additional polynomial of
	the form $Q(x-y)$, where $Q$ is arbitrary but of fixed degree. We then
	decompose the operator into local and far parts at a scale determined
	by the size of the coefficients of the highest-degree terms of the
	nonconvolution component. The former is treated by a Taylor expansion
	about the diagonal and the induction hypothesis, while the latter is
	treated by the angular decay estimates. Our argument yields $L^{p}$
	estimates for angular kernels in $L^{q}(\mathbb{S}^{n-1})$ with a
	constant of order $q'=q/(q-1)$ as $q\downarrow 1$.
	The desired $L\log L(\mathbb{S}^{n-1})$ estimate then follows from
	Sato's decomposition, with uniformity in the coefficients of the
	phase preserved.
	\section{Algebraic reduction of polynomial phases}
	\label{sec:2}
	
	For $m\geq3$, let $\mathcal{V}_m$ be the
	space of real homogeneous polynomials of
	degree $m$ on $\mathbb{R}^{2n}$ equipped with coefficient inner product.
	
	We introduce the differential operator
	\begin{equation}
		\mathcal{C}_mP
		=
		\left(
		\mathcal{D}_{ijk}P
		\right)_{1\leq i,j,k\leq n},
		\qquad
		P\in\mathcal{V}_m,
		\label{eq:2.1}
	\end{equation}
	where $\mathcal{D}_{ijk}
	=
	\partial_{x_i}\partial_{y_j}
	(\partial_{x_k}+\partial_{y_k})$. Thus
	\(
	\mathcal{C}_m:
	\mathcal{V}_m
	\longrightarrow
	\bigl(\mathcal{V}_{m-3}\bigr)^{n^3}.
	\)
	
	Define the subspace
	\begin{equation}
		\mathcal{E}_m
		=
		\left\{
		F(x)+G(y)+Q(x-y):
		F,G,Q\in\mathcal{V}_m(\mathbb{R}^n)
		\right\}.
		\label{eq:2.2}
	\end{equation}

	\begin{lemma}
		\label{lem:2.1}
		For every integer $m\geq3$,
		\begin{equation}
			\ker\mathcal{C}_m=\mathcal{E}_m.
			\label{eq:2.3}
		\end{equation}
	\end{lemma}
	
	\begin{proof}
		The inclusion
		$\mathcal{E}_m\subseteq\ker\mathcal{C}_m$
		follows immediately from the definition
		of $\mathcal{D}_{ijk}$.
		
		Conversely, suppose that
		$P\in\ker\mathcal{C}_m$.
		Set
		\[
		M_{ij}(x,y)
		=
		\partial_{x_i}\partial_{y_j}P(x,y).
		\]
		Since
		\(
		(\partial_{x_k}+\partial_{y_k})M_{ij}=0
		\)
		for all $i,j,k$, there exists a
		homogeneous polynomial
		$N_{ij}(z)$ of degree $m-2$ such that
		\begin{equation}
			M_{ij}(x,y)=N_{ij}(x-y).
			\label{eq:2.4}
		\end{equation}
		To see this, fix $x,y,a\in\mathbb R^n$ and define
		\(
		\psi(t)=M_{ij}(x+ta,y+ta).
		\)
		By the chain rule,
		\[
		\psi'(t)
		=\sum_{k=1}^n a_k
		\bigl(\partial_{1,k}M_{ij}
		+\partial_{2,k}M_{ij}\bigr)
		(x+ta,y+ta)
		=0,
		\]
		where $\partial_{1,k}$ and $\partial_{2,k}$ denote
		differentiation with respect to the $k$-th coordinate
		of the first and second arguments, respectively.
		Hence $\psi$ is constant, and therefore
		\[
		M_{ij}(x+a,y+a)=M_{ij}(x,y).
		\]
		Taking $a=-y$, we obtain
		\(
		M_{ij}(x,y)=M_{ij}(x-y,0).
		\)
		Thus, defining
		\[
		N_{ij}(w):=M_{ij}(w,0),
		\]
		gives the desired representation.
		Finally, since $P$ is homogeneous of degree $m$,
		each $M_{ij}$, and hence each $N_{ij}$, is
		homogeneous of degree $m-2$.
		
		Commutation of the partial derivatives
		with respect to $x$ and $y$ gives
		\begin{equation}
			\partial_kN_{ij}
			=
			\partial_iN_{kj}
			=
			\partial_jN_{ik}.
			\label{eq:2.5}
		\end{equation}
		Consequently, 
		\(
		\partial_k(N_{ij}-N_{ji})=0.
		\)
		Thus $N_{ij}-N_{ji}$ is constant.
		Since $N_{ij}-N_{ji}$ is homogeneous of degree
		$m-2\geq1$, it follows that
		\begin{equation}
			N_{ij}=N_{ji}.
			\label{eq:2.6}
		\end{equation}
		
		Now define
		\(
		S(z)=\sum_{i,j=1}^n z_iN_{ij}(z)z_j.
		\)
		By \eqref{eq:2.5}, \eqref{eq:2.6},
		and Euler's identity for homogeneous
		polynomials, we have
		\(
		\partial_iS(z)
		=
		m\sum_{j=1}^nN_{ij}(z)z_j,
		\)
		and therefore
		\begin{equation}
			\partial_i\partial_jS(z)
			=
			m(m-1)N_{ij}(z).
			\label{eq:2.7}
		\end{equation}
		
		Set
		\(
		Q(z)=-\frac{S(z)}{m(m-1)}.
		\)
		Then $Q$ is homogeneous of degree
		$m$, and
		\(
		\partial_i\partial_jQ(z)=-N_{ij}(z).
		\)
		Hence, by \eqref{eq:2.4},
		\(
		\partial_{x_i}\partial_{y_j}
		\bigl(P(x,y)-Q(x-y)\bigr)=0
		\)
		for every $i,j$. It follows that
		\(
		P(x,y)-Q(x-y)=F(x)+G(y).
		\)
		Homogeneity allows $F$ and $G$ to
		be chosen homogeneous of degree $m$.
		Thus $P\in\mathcal{E}_m$, proving
		\eqref{eq:2.3}.
	\end{proof}
	
	We now apply the finite-dimensional
	singular-value decomposition.
	
	\begin{proposition}
		\label{prop:2.2}
		For every $m\geq3$, there exist constants
		$0<c_{n,m}\leq C_{n,m}<\infty$ such that if 
		$P_m\in\mathcal{V}_m$, then
		\begin{equation}
			P_m=E_m+R_m,
			\qquad
			E_m\in\mathcal{E}_m,
			\quad
			R_m\in\mathcal{E}_m^\perp,
			\label{eq:2.8}
		\end{equation}
		and 
		\begin{equation}
			c_{n,m}\|R_m\|_{\mathcal{V}_m}
			\leq
			\|\mathcal{C}_mP_m\|
			\leq
			C_{n,m}\|R_m\|_{\mathcal{V}_m}.
			\label{eq:2.9}
		\end{equation}
		
		Here the target of $\mathcal{C}_m$
		is equipped with the Euclidean norm
		of all its polynomial coefficients.
	\end{proposition}
	
	\begin{proof}
		We use the orthogonal decomposition theorem and
		the singular value decomposition for linear maps
		between finite-dimensional inner-product spaces.
		
		Since $\mathcal{V}_m$ is finite-dimensional,
		so is its subspace $\mathcal{E}_m$.
		By the orthogonal decomposition theorem,
		\[
		\mathcal{V}_m
		=
		\mathcal{E}_m\oplus\mathcal{E}_m^\perp.
		\]
		
		Consequently, every $P_m\in\mathcal{V}_m$
		has a unique representation
		\[
		P_m=E_m+R_m,
		\qquad
		E_m\in\mathcal{E}_m,
		\quad
		R_m\in\mathcal{E}_m^\perp.
		\]
		This establishes \eqref{eq:2.8}.
		Since $\mathcal{E}_m=\ker\mathcal{C}_m$,
		we have $\mathcal{C}_mE_m=0$.
		Hence, by linearity,
		\(
		\mathcal{C}_mP_m
		=
		\mathcal{C}_mR_m.\)
		
		Consider the restricted map
		\[
		A_m
		:=
		\mathcal{C}_m\big|_{\mathcal{E}_m^\perp}.
		\]
		
		Clearly, $A_m$ is injective.
		If $\mathcal{E}_m^\perp=\{0\}$, then
		\eqref{eq:2.9} holds trivially.
		
		We may therefore assume that
		\(
		r:=\dim\mathcal{E}_m^\perp\geq1.
		\) Since $A_m$ is injective, zero is not
		a singular value of $A_m$.
		We may therefore write its singular values as
		\[
		\sigma_1\geq\sigma_2\geq\cdots
		\geq\sigma_r>0.
		\]
		By the singular value decomposition,
		there exist an orthonormal basis
		$e_1,\ldots,e_r$ of $\mathcal{E}_m^\perp$
		and an orthonormal family
		$f_1,\ldots,f_r$ in the target space such that
		\begin{equation}
			A_mR_m
			=
			\sum_{j=1}^{r}
			\sigma_j
			\langle R_m,e_j\rangle_{\mathcal{V}_m}f_j,
			\qquad
			R_m\in\mathcal{E}_m^\perp.
			\label{eq:2.10}
		\end{equation}
		Because $f_1,\ldots,f_r$ are orthonormal,
		equation \eqref{eq:2.10} gives
		\[
		\|A_mR_m\|^2
		=
		\sum_{j=1}^{r}
		\sigma_j^2
		\left|
		\langle R_m,e_j\rangle_{\mathcal{V}_m}
		\right|^2.
		\]
		Since
		$\sigma_r\leq\sigma_j\leq\sigma_1$,
		we obtain
		\[
		\begin{aligned}
			\sigma_r^2
			\sum_{j=1}^{r}
			|\langle R_m,e_j\rangle_{\mathcal{V}_m}|^2
			\leq
			\|A_mR_m\|^2
			\leq
			\sigma_1^2
			\sum_{j=1}^{r}
			|\langle R_m,e_j\rangle_{\mathcal{V}_m}|^2.
		\end{aligned}
		\]
		Because $e_1,\ldots,e_r$ form an
		orthonormal basis of $\mathcal{E}_m^\perp$,
		\[
		\sum_{j=1}^{r}
		|\langle R_m,e_j\rangle_{\mathcal{V}_m}|^2
		=
		\|R_m\|_{\mathcal{V}_m}^2.
		\]
		
		Consequently,
		\[
		\sigma_r^2\|R_m\|_{\mathcal{V}_m}^2
		\leq
		\|A_mR_m\|^2
		\leq
		\sigma_1^2\|R_m\|_{\mathcal{V}_m}^2.
		\]
		
		Taking square roots yields
		\begin{equation}
			\sigma_r\|R_m\|_{\mathcal{V}_m}
			\leq
			\|A_mR_m\|
			\leq
			\sigma_1\|R_m\|_{\mathcal{V}_m}.
			\label{eq:2.11}
		\end{equation}
		This completes the proof.
	\end{proof}
	
	The decisive consequence is a
	coefficient-independent oscillatory
	scale.
	
	\begin{lemma}
		\label{lem:2.3}
		Let $m\geq3$ and let $B$ be a fixed
		nonempty open ball in $\mathbb{R}^{2n}$.
		Suppose that
		\(
		R_m\in\mathcal{E}_m^\perp,
		\,
		R_m\neq0,
		\)
		and set
		\begin{equation}
			\kappa=\|R_m\|_{\mathcal{V}_m},
			\qquad
			\rho=\kappa^{-1/m}.
			\label{eq:2.12}
		\end{equation}
		
		Let $P_{<m}(x,y)$ be any real
		polynomial of degree at most $m-1$,
		and let $Q(z)$ be any real polynomial.
		
		For $c\in\mathbb{R}^n$ and $R>0$,
		define
		\begin{equation}
			\begin{aligned}
				\Phi_{c,R}(u,v)
				={}R_m(c+Ru,c+Rv)
				+P_{<m}(c+Ru,c+Rv)
				+Q(R(u-v)).
			\end{aligned}
			\label{eq:2.13}
		\end{equation}
		
		Then
		\begin{equation}
			\max_{1\leq i,j,k\leq n}
			\sup_{(u,v)\in B}
			|\mathcal{D}_{ijk}\Phi_{c,R}(u,v)|
			\geq
			c_{n,m,B}\kappa R^m,
			\label{eq:2.14}
		\end{equation}
		where $c_{n,m,B}>0$ is independent
		of $c,R,P_{<m},Q$, and the coefficients
		of $R_m$.
	\end{lemma}
	
	\begin{proof}
		Set $d=m-3$ and write $z=(u,v)\in\mathbb R^{2n}$.
		On the finite-dimensional space of real polynomials
		\(
		F(z)=\sum_{|\gamma|\leq d}a_\gamma z^\gamma
		\)
		of degree at most $d$, the quantities
		\(
		\sup_{z\in B}|F(z)|
		\,\text{and}\,
		\sum_{|\gamma|\leq d}|a_\gamma|
		\)
		define norms. 
		Thus, by equivalence of norms on finite-dimensional
		vector spaces, there exists
		a constant $C_{n,d,B}>0$ such that
		\[
		\sup_{z\in B}|F(z)|
		\geq C_{n,d,B}
		\sum_{|\gamma|\leq d}|a_\gamma|
		\]
		for every polynomial $F$ of degree at most $d$.
		
		Now set $G=R_m+P_{<m}$ and $a=(c,c)$.
		By Taylor's formula,
		\[
		G(a+Rz)
		=
		\sum_{|\gamma|\leq m}
		\frac{R^{|\gamma|}}{\gamma!}
		(\partial^\gamma G)(a)z^\gamma.
		\]
		For $|\gamma|=m$, we have
		\[
		(\partial^\gamma G)(a)
		=
		(\partial^\gamma R_m)(a)
		=
		(\partial^\gamma R_m)(0),
		\]
		since $\deg P_{<m}\leq m-1$ and every derivative
		of total order $m$ of $R_m$ is constant.
		Furthermore, by homogeneity of $R_m$, its Taylor
		expansion about the origin gives
		\[
		R_m(z)=
		\sum_{|\gamma|=m}
		\frac{(\partial^\gamma R_m)(0)}{\gamma!}
		z^\gamma.
		\]
		Consequently,
		\[
		G(a+Rz)
		=
		R^mR_m(z)
		+
		\sum_{|\gamma|\leq m-1}
		\frac{R^{|\gamma|}}{\gamma!}
		(\partial^\gamma G)(a)z^\gamma.
		\]
		
		On the other hand, by the chain rule,
		\[
		\begin{aligned}
			(\partial_{u_k}+\partial_{v_k})
			Q(R(u-v))=
			R(\partial_kQ)(R(u-v))
			-R(\partial_kQ)(R(u-v))
			=0.
		\end{aligned}
		\]
		Hence
		\(
		\mathcal D_{ijk}Q(R(u-v))=0.
		\)
		
		$\mathcal D_{ijk}$  maps homogeneous polynomials of degree $\ell\geq3$ into homogeneous polynomials of
		degree $\ell-3$ 
		and cancels polynomials of degree at most two.
		Thus, writing
		\[
		\mathcal D_{ijk}R_m(z)
		=
		\sum_{|\gamma|=d}a_\gamma^{ijk}z^\gamma,
		\]
		we obtain
		\begin{equation}
			\mathcal D_{ijk}\Phi_{c,R}(z)
			=
			R^m\sum_{|\gamma|=d}a_\gamma^{ijk}z^\gamma
			+
			\sum_{|\gamma|<d}b_\gamma^{ijk}z^\gamma,
			\label{eq:2.15}
		\end{equation}
		where the second sum is empty when $d=0$.
		
		Applying the preceding polynomial norm estimate
		to \eqref{eq:2.15} and considering only the
		coefficients of degree $d$, we obtain
		\[
		\sup_{z\in B}
		|\mathcal D_{ijk}\Phi_{c,R}(z)|
		\geq
		C_{n,d,B}R^m
		\sum_{|\gamma|=d}|a_\gamma^{ijk}|.
		\]
		Taking the maximum over $i,j,k$ and noting that
		\[
		\begin{aligned}
			\|\mathcal C_mR_m\|
			&=
			\left(
			\sum_{i,j,k=1}^{n}
			\sum_{|\gamma|=d}
			|a_\gamma^{ijk}|^2
			\right)^{1/2}\\
			&\leq
			n^{3/2}
			\max_{1\leq i,j,k\leq n}
			\sum_{|\gamma|=d}|a_\gamma^{ijk}|,
		\end{aligned}
		\]
		we obtain
		\begin{equation}
			\begin{aligned}
				\max_{1\leq i,j,k\leq n}
				\sup_{z\in B}
				|\mathcal D_{ijk}\Phi_{c,R}(z)|
				\geq
				c_{n,m,B}R^m\|\mathcal C_mR_m\|.
			\end{aligned}
			\label{eq:2.16}
		\end{equation}
		
		Finally, since $R_m\in\mathcal E_m^\perp$,
		the lower bound in \eqref{eq:2.9} gives
		\[
		\|\mathcal C_mR_m\|
		\geq c_{n,m}\|R_m\|_{\mathcal V_m}
		=c_{n,m}\kappa.
		\]
		Combining this with \eqref{eq:2.16} and adjusting
		the constant, we obtain
		\[
		\max_{1\leq i,j,k\leq n}
		\sup_{z\in B}
		|\mathcal D_{ijk}\Phi_{c,R}(z)|
		\geq c_{n,m,B}\kappa R^m.
		\]
		All constants depend only on $n$, $m$, $B$,
		and the fixed norms on the polynomial spaces.
		In particular, they are independent of $c$, $R$,
		$P_{<m}$, $Q$, and the coefficients of $R_m$.
	\end{proof}
	In particular, if $R\geq\rho$,
	then
	\begin{equation}
		\max_{i,j,k}
		\sup_{(u,v)\in B}
		|\mathcal{D}_{ijk}\Phi_{c,R}(u,v)|
		\geq
		c_{n,m,B}.
		\label{eq:2.17}
	\end{equation}
	All subsequent estimates will be
	independent of the coefficients
	of that phase.
	\section{Oscillatory decay for rough annular kernels}
	\label{sec:3}
	
	In this section, we establish the oscillatory
	estimate required for the nonconvolution
	part of the polynomial phase.
	
	We use the quantitative assertion of Theorem~2.3 of
	Christ--Li--Tao--Thiele~\cite{ChristLiTaoThiele2005} in the following form.
	Fix linear subspaces $W_1,\dots,W_N\subset\mathbb R^m$ of a common
	dimension, a cutoff $\eta\in C_c^1(\mathbb R^m)$, a degree bound
	$D\in\mathbb N$, and $c>0$. Fix unit vectors
	$w_\nu\in W_\nu^\perp$ and put
	\[
	L=\prod_{\nu=1}^N(w_\nu\cdot\nabla).
	\]
	There exist $A<\infty$ and $\delta>0$, depending only on the fixed
	data, such that for every real polynomial $P$ with $\deg P\le D$ and
	\[
	\sup_{|X|\le1}|LP(X)|\ge c,
	\]
	for every $t\in\mathbb R$, and every $F_\nu\in L^\infty(W_\nu)$,
	\begin{equation}\label{eq:3.1}
		\left|\int_{\mathbb R^m}e^{itP(X)}
		\prod_{\nu=1}^N F_\nu(\pi_\nu X)\eta(X)\,dX\right|
		\le A(1+|t|)^{-\delta}\prod_{\nu=1}^N\|F_\nu\|_\infty,
	\end{equation}
	where $\pi_\nu$ is orthogonal projection onto $W_\nu$.
	Crucially, $A$ and $\delta$ are uniform over all such $P$;
	no upper bound on its coefficients is assumed.

	\begin{lemma}\label{lem:3.1}
		Let $n,D\in\mathbb N$ and fix
		$\eta\in C_c^\infty(\mathbb R^{2n})$.
		There exist constants $C>0$ and $\varepsilon>0$, depending only
		on $n,D,$ and $\eta$, with the following property.
		Suppose that $\Phi:\mathbb R^{2n}\to\mathbb R$ is a polynomial
		of degree at most $D$ and that, for some $\lambda\ge1$,
		\begin{equation}\label{eq:3.2}
			\max_{1\le i,j,k\le n}
			\sup_{|(u,v)|\le1}|\mathcal D_{ijk}\Phi(u,v)|
			\ge\lambda.
		\end{equation}
		Then, for every $1<q<\infty$, $f,g\in L^2(\mathbb R^n)$,
		and $a\in L^q(\mathbb R^n)$,
		\begin{equation}\label{eq:3.3}
			\begin{aligned}
				\left|\iint_{\mathbb R^{2n}} e^{i\Phi(u,v)}
				f(v)\overline{g(u)}a(u-v)\eta(u,v)\,du\,dv\right|
				\le C\lambda^{-\varepsilon/q'}
				\|f\|_2\|g\|_2\|a\|_q.
			\end{aligned}
		\end{equation}
		The integral is absolutely convergent, and the constants are
		independent of $q$, $\lambda$, and the coefficients of $\Phi$.
	\end{lemma}
	
	\begin{proof}
		Define
		\[
		\Lambda_\Phi(f,g,a)
		=\iint_{\mathbb R^{2n}} e^{i\Phi(u,v)}
		f(v)\overline{g(u)}a(u-v)\eta(u,v)\,du\,dv.
		\]
		
		There exists \(R>0\) such that, with
		\(K=\overline{B_{\mathbb{R}^n}(0,2R)}\), we have
		\(
		|\eta(u,v)|\le \|\eta\|_\infty\mathbf 1_K(u-v).
		\)
		
		By Tonelli's theorem, translation invariance of the Lebesgue
		integral, Cauchy--Schwarz inequality, and
		Hölder's inequality, we have
		\begin{align}
			&\iint_{\mathbb R^{2n}}
			|f(v)|\,|g(u)|\,|a(u-v)|\,|\eta(u,v)|\,du\,dv
			\notag\\[6pt]
			&\quad\le \|\eta\|_\infty
			\int_{\mathbb R^n}|f(v)|
			\int_{\mathbb R^n}|g(u)|\,|a(u-v)|
			\mathbf 1_K(u-v)\,du\,dv
			\notag\\[6pt]
			&\quad=\|\eta\|_\infty
			\int_{\mathbb R^n}|f(v)|
			\int_K|g(u+v)|\,|a(u)|\,du\,dv
			\notag\\[6pt]
			&\quad=\|\eta\|_\infty
			\int_K|a(u)|
			\int_{\mathbb R^n}|f(v)|\,|g(u+v)|\,dv\,du
			\notag\\[6pt]
			&\quad\le \|\eta\|_\infty
			\int_K|a(u)|\,\|f\|_2\|g(\cdot+u)\|_2\,du
			\notag\\[6pt]
			&\quad=\|\eta\|_\infty\|f\|_2\|g\|_2
			\int_K|a(u)|\,du
			\notag\\[6pt]
			&\quad\le \|\eta\|_\infty\|f\|_2\|g\|_2
			|K|^{\frac{1}{q'}}\|a\|_q.
			\label{eq:3.4}
		\end{align}
		Now, consider the following three $n$-dimensional subspaces of
		$\mathbb R^{2n}$:
		\[
		W_1=\{(0,z):z\in\mathbb R^n\},\quad
		W_2=\{(z,0):z\in\mathbb R^n\},\quad
		W_3=\{(z,-z):z\in\mathbb R^n\}.
		\]
		Their orthogonal projections satisfy
		\[
		\pi_1(u,v)=(0,v),\quad
		\pi_2(u,v)=(u,0),\quad
		\pi_3(u,v)=\left(\frac{u-v}{2},\frac{v-u}{2}\right).
		\]
		For bounded $f,g,a$ define functions on the corresponding subspaces by
		\[
		F_1(0,z)=f(z),\quad
		F_2(z,0)=\overline{g(z)},\quad
		F_3(z,-z)=a(2z).
		\]
		Then
		\[
		\Lambda_\Phi(f,g,a)
		=\int_{\mathbb R^{2n}}e^{i\Phi(X)}
		\prod_{\nu=1}^3F_\nu(\pi_\nu X)\eta(X)\,dX,
		\]
		and $\|F_1\|_\infty=\|f\|_\infty$,
		$\|F_2\|_\infty=\|g\|_\infty$,
		$\|F_3\|_\infty=\|a\|_\infty$.
		
		Choose indices $i,j,k$ for which \eqref{eq:3.2} holds,
		let $e_1,\ldots,e_n$ be the coordinate unit vectors of
		$\mathbb R^n$, and set
		\[
		w_1=(e_i,0),\qquad
		w_2=(0,e_j),\qquad
		w_3=2^{-1/2}(e_k,e_k).
		\]
		Each $w_\nu$ is a unit vector in $W_\nu^\perp$. Hence
		\[
		L_{ijk}:=\prod_{\nu=1}^3(w_\nu\cdot\nabla)
		=2^{-1/2}\mathcal D_{ijk}.
		\]
		Set $\Psi=\lambda^{-1}\Phi$. Then $\deg\Psi\le D$ and
		\[
		\sup_{|X|\le1}|L_{ijk}\Psi(X)|
		=\frac1{\sqrt2\lambda}
		\sup_{|X|\le1}|\mathcal D_{ijk}\Phi(X)|
		\ge\frac1{\sqrt2}.
		\]
		Applying \eqref{eq:3.1} with $P=\Psi$,
		$t=\lambda$, and $c=2^{-1/2}$, we obtain constants
		$A_{ijk}>0$ and $\delta_{ijk}>0$ such that
		\[
		|\Lambda_\Phi(f,g,a)|
		\le A_{ijk}(1+\lambda)^{-\delta_{ijk}}
		\|f\|_\infty\|g\|_\infty\|a\|_\infty.
		\]
		Since there are only $n^3$ triples, we may take
		\[
		C_0=\max_{i,j,k} A_{ijk},\qquad
		\varepsilon_0=\min_{i,j,k}\delta_{ijk}>0.
		\]
		Using $\lambda\ge1$, we conclude that
		\begin{equation}\label{eq:3.5}
			|\Lambda_\Phi(f,g,a)|
			\le C_0\lambda^{-\varepsilon_0}
			\|f\|_\infty\|g\|_\infty\|a\|_\infty.
		\end{equation}
		The constants $C_0,\varepsilon_0$ depend only on $n,D,\eta$,
		not on the coefficients of $\Phi$ or on $\lambda$.
		
		Next, fix $a\in L^\infty(\mathbb R^n)$ and define
		\[
		T_af(u)=\int_{\mathbb R^n}e^{i\Phi(u,v)}
		f(v)a(u-v)\eta(u,v)\,dv.
		\]
		The operator \(T_a\) is well-defined
		on $L^1+L^\infty$. 
		Taking absolute values gives
		\begin{equation}\label{eq:3.6}
			\|T_af\|_\infty
			\le \|\eta\|_\infty\|a\|_\infty\|f\|_1,
			\qquad f\in L^1.
		\end{equation}
		If $f\in L^\infty$, then $T_af\in L^1$. Moreover, for every $g\in L^\infty$,
		\[
		\int T_af(u)\overline{g(u)}\,du=\Lambda_\Phi(f,g,a).
		\]
		By \eqref{eq:3.5}, we get
		\begin{equation}\label{eq:3.7}
			\|T_af\|_1
			\le C_0\lambda^{-\varepsilon_0}
			\|a\|_\infty\|f\|_\infty,
			\qquad f\in L^\infty.
		\end{equation}
		Apply the Riesz--Thorin theorem to
		\eqref{eq:3.6} and \eqref{eq:3.7}
		with  $\theta=1/2$. Since
		\[
		\frac12=\frac{1-\theta}{1}+\frac\theta\infty
		=\frac{1-\theta}{\infty}+\frac\theta1,
		\]
		we obtain, initially for finitely simple $f$ and then by density
		for all $f\in L^2$,
		\[
		\|T_af\|_2
		\le (C_0\|\eta\|_\infty)^{1/2}
		\lambda^{-\varepsilon_0/2}\|a\|_\infty\|f\|_2.
		\]
		Writing $C_1=(C_0\|\eta\|_\infty)^{1/2}$, Cauchy--Schwarz inequality
		and \eqref{eq:3.4} therefore yield, for all $f,g\in L^2$ and $a\in L^\infty$,
		\begin{equation}\label{eq:3.8}
			|\Lambda_\Phi(f,g,a)|
			\le C_1\lambda^{-\varepsilon_0/2}
			\|f\|_2\|g\|_2\|a\|_\infty.
		\end{equation}

		Fix $f,g\in L^2(\mathbb R^n)$ and define
		\[
		B_\Phi(u)=\int_{\mathbb R^n}
		e^{i\Phi(u+v,v)}f(v)\overline{g(u+v)}
		\eta(u+v,v)\,dv.
		\]
		By Cauchy--Schwarz, we have
		\begin{equation}\label{eq:3.9}
			\|B_\Phi\|_\infty
			\le\|\eta\|_\infty\|f\|_2\|g\|_2.
		\end{equation}
		In view of \eqref{eq:3.9} and the compact support of \(B_\Phi(u)\), we deduce that $B_\Phi\in L^1\cap L^\infty$.
		
		By equation \eqref{eq:3.4}, we have
		\begin{equation}\label{eq:3.10}
			\Lambda_\Phi(f,g,a)=\int_{\mathbb R^n}a(u)B_\Phi(u)\,du
		\end{equation}
		for every $a\in L^\infty\cup L^q$.
		Equations \eqref{eq:3.8} and \eqref{eq:3.10} give
		\begin{equation}\label{eq:3.11}
			\|B_\Phi\|_1
			\le C_1\lambda^{-\varepsilon_0/2}\|f\|_2\|g\|_2.
		\end{equation}
		Consequently, we have
		\begin{align*}
			\|B_\Phi\|_{q'}
			&\le\|B_\Phi\|_1^{1/q'}
			\|B_\Phi\|_\infty^{1-1/q'}\\
			&\le C_1^{1/q'}\|\eta\|_\infty^{1-1/q'}
			\lambda^{-\varepsilon_0/(2q')}
			\|f\|_2\|g\|_2.
		\end{align*}
		Therefore,
		\[
		|\Lambda_\Phi(f,g,a)|
		\le\|a\|_q\|B_\Phi\|_{q'}
		\le C_1^{1/q'}\|\eta\|_\infty^{1-1/q'}
		\lambda^{-\varepsilon_0/(2q')}
		\|f\|_2\|g\|_2\|a\|_q.
		\]
		Finally, put
		\[
		\varepsilon=\frac{\varepsilon_0}{2},\qquad
		C=\max\{1,C_1,\|\eta\|_\infty\}.
		\]
		Since $0<1/q'<1$,
		$C_1^{1/q'}\|\eta\|_\infty^{1-1/q'}\le C$.
		This proves \eqref{eq:3.3} with constants depending only on
		$n,D,\eta$, uniformly in $q,\lambda$, and all coefficients of
		$\Phi$.
	\end{proof}

	For $R>0$, define the annular kernel
	\begin{equation}
		K_R(z)
		=
		K_{\Omega,h}(z)
		\mathbf{1}_{\{R<|z|<2R\}},\qquad K_{\Omega,h}(z)=\frac{\Omega(z/|z|)\,h(|z|)}{|z|^n}.
		\label{eq:3.12}
	\end{equation}
	
	\begin{proposition}
		\label{prop:3.2}
		Let $3\leq m\leq D$, and suppose that
		\[
		R_m\in\mathcal{E}_m^\perp,
		\qquad
		\kappa=\|R_m\|_{\mathcal{V}_m}>0.
		\]
		Let $P_{<m}(x,y)$ be any real
		polynomial of degree at most $m-1$,
		and let $Q(z)$ be any real polynomial
		of degree at most $D$.
		
		Let
		\begin{equation}
			\Theta(x,y)
			=
			R_m(x,y)+P_{<m}(x,y)+Q(x-y),
			\label{eq:3.13}
		\end{equation}
		and define
		\begin{equation}
			T_Rf(x)
			=
			\int_{\mathbb{R}^n}
			e^{i\Theta(x,y)}
			K_R(x-y)f(y)\,dy.
			\label{eq:3.14}
		\end{equation}
		
		For $1<q\leq\min\{2,\gamma\}$, there
		exist constants $C,\varepsilon>0$,
		depending only on $n,D,\gamma$, such
		that whenever $\kappa R^m\geq1$,
		\begin{equation}
			\|T_R\|_{L^2\to L^2}
			\leq
			C\|\Omega\|_q\|h\|_{\Delta_\gamma}
			(\kappa R^m)^{-\varepsilon/q'}.
			\label{eq:3.15}
		\end{equation}
		
		The constants are independent of
		$R,\kappa$, and all coefficients
		of $R_m,P_{<m}$, and $Q$.
	\end{proposition}
	
	\begin{proof}
		Notice that if 
		\begin{equation*}
			a_R(w)
			=
			\frac{\Omega(w/|w|)h(R|w|)}{|w|^n}\,\mathbf{1}_{\{1<|w|<2\}},
		\end{equation*}
		then by polar coordinates, we have
		\begin{equation*}
			\begin{aligned}
				\|a_R\|_q^q
				&\leq
				C_n\|\Omega\|_q^q
				\int_1^2|h(Rr)|^q\,dr\\
				&\leq
				C_n\|\Omega\|_q^q
				\left(
				\frac1R\int_R^{2R}
				|h(t)|^\gamma\,dt
				\right)^{q/\gamma}.
			\end{aligned}
		\end{equation*}
		Consequently,
		\begin{equation}
			\|a_R\|_q
			\leq
			C_{n,\gamma}
			\|\Omega\|_q\|h\|_{\Delta_\gamma}.
			\label{eq:3.16}
		\end{equation}
		
		Partition $\mathbb{R}^n$ into
		half-open cubes
		\[
		Q_\nu
		=
		c_\nu+R[-1/2,1/2)^n, \quad c_\nu=R\nu,
		\quad \nu\in\mathbb{Z}^n,
		\]
		and set
		\(
		Q_\nu^*
		=
		c_\nu+R[-3,3]^n.
		\)
		
		Since $K_R(x-y)$ vanishes unless
		$|x-y|<2R$, we have
		\begin{equation}
			\mathbf{1}_{Q_\nu}T_Rf
			=
			\mathbf{1}_{Q_\nu}
			T_R(f\mathbf{1}_{Q_\nu^*}).
			\label{eq:3.17}
		\end{equation}
		
		Fix $\nu$ and make the change of
		variables
		\[
		x=c_\nu+Ru,\qquad
		y=c_\nu+Rv.
		\]
		The new phase is
		\(
		\Phi_{\nu,R}(u,v)
		=
		\Theta(c_\nu+Ru,c_\nu+Rv).
		\)
		By Lemma \ref{lem:2.3}, there is
		a constant $c_0=c_0(n,m)>0$ such
		that
		\begin{equation}
			\max_{i,j,k}
			\sup_{|(u,v)|\leq1}
			|\mathcal{D}_{ijk}
			\Phi_{\nu,R}(u,v)|
			\geq c_0\kappa R^m.
			\label{eq:3.18}
		\end{equation}
		
		Choose fixed smooth compactly supported
		functions $\chi_1,\chi_2$ on
		$\mathbb{R}^n$ such that
		\[
		\chi_1=1\quad\text{on }[-1/2,1/2]^n,
		\qquad
		\chi_2=1\quad\text{on }[-3,3]^n,
		\]
		and set $\eta(u,v)=\chi_1(u)\chi_2(v)$.
		
		For $f,g\in L^2(\mathbb{R}^n)$,
		the change of variables above gives
		\begin{equation}
			\begin{aligned}
				\langle\mathbf{1}_{Q_\nu}T_Rf,g\rangle
				=
				R^n\iint
				&e^{i\Phi_{\nu,R}(u,v)}
				a_R(u-v)\\
				&\times f_\nu(v)
				\overline{g_\nu(u)}
				\eta(u,v)\,du\,dv,
			\end{aligned}
			\label{eq:3.19}
		\end{equation}
		where
		\[
		f_\nu(v)
		=
		f(c_\nu+Rv)
		\mathbf{1}_{[-3,3]^n}(v)
		\]
		and
		\[
		g_\nu(u)
		=
		g(c_\nu+Ru)
		\mathbf{1}_{[-1/2,1/2)^n}(u).
		\]
		
		Notice that
		\begin{equation}
			\|f_\nu\|_2
			=
			R^{-n/2}\|f\mathbf{1}_{Q_\nu^*}\|_2,
			\qquad
			\|g_\nu\|_2
			=
			R^{-n/2}\|g\mathbf{1}_{Q_\nu}\|_2.
			\label{eq:3.20}
		\end{equation}
		
		Applying Lemma \ref{lem:3.1} to
		\eqref{eq:3.19}, with
		\eqref{eq:3.18} and \eqref{eq:3.16},
		we obtain
		\begin{equation}
			\begin{aligned}
				|\langle\mathbf{1}_{Q_\nu}T_Rf,g\rangle|
				\leq{}&
				C\|\Omega\|_q\|h\|_{\Delta_\gamma}
				(\kappa R^m)^{-\varepsilon/q'}\\
				&\times
				\|f\mathbf{1}_{Q_\nu^*}\|_2
				\|g\mathbf{1}_{Q_\nu}\|_2.
			\end{aligned}
			\label{eq:3.21}
		\end{equation}
		
		For $c_0\kappa R^m<1$,
		the same estimate follows from the
		nonoscillatory bound \eqref{eq:3.4}.

		Finally, by the fact that
		$\sum_{\nu\in\mathbb{Z}^n}\mathbf{1}_{Q_\nu^*}(x)\leq 7^n$ and
		Cauchy--Schwarz inequality, we get
		\begin{equation}
			\begin{aligned}
				|\langle T_Rf,g\rangle|
				&\leq
				C\|\Omega\|_q\|h\|_{\Delta_\gamma}
				(\kappa R^m)^{-\varepsilon/q'}\\
				&\quad\times
				\left(
				\sum_\nu
				\|f\mathbf{1}_{Q_\nu^*}\|_2^2
				\right)^{1/2}
				\left(
				\sum_\nu
				\|g\mathbf{1}_{Q_\nu}\|_2^2
				\right)^{1/2}\\
				&\leq
				C\|\Omega\|_q\|h\|_{\Delta_\gamma}
				(\kappa R^m)^{-\varepsilon/q'}
				\|f\|_2\|g\|_2.
			\end{aligned}
			\label{eq:3.22}
		\end{equation}
		
		This proves \eqref{eq:3.15}.
	\end{proof}

	\begin{proposition}
		\label{prop:3.3}
		Under the assumptions of
		Proposition \ref{prop:3.2}, let
		\(
		\rho=\kappa^{-1/m}.
		\)
		For $1<p<\infty$ and
		$1<q\leq\min\{2,\gamma\}$, the operator
		\begin{equation}
			T^{\mathrm{far}}f(x)
			=
			\int_{|x-y|\geq\rho}
			e^{i\Theta(x,y)}
			K_{\Omega,h}(x-y)f(y)\,dy
			\label{eq:3.23}
		\end{equation}
		satisfies
		\begin{equation}
			\|T^{\mathrm{far}}f\|_p
			\leq
			C_{n,D,p,\gamma}\,
			q'\|\Omega\|_q
			\|h\|_{\Delta_\gamma}\|f\|_p.
			\label{eq:3.24}
		\end{equation}
		The constant is independent of
		all coefficients of $\Theta$.
	\end{proposition}
	
	\begin{proof}
		By Minkowski's convolution inequality,
		\begin{equation}
			\|T_R\|_{L^1\to L^1}
			+
			\|T_R\|_{L^\infty\to L^\infty}
			\leq
			C_{n,\gamma}
			\|\Omega\|_q\|h\|_{\Delta_\gamma}.
			\label{eq:3.25}
		\end{equation}
		
		Combining \eqref{eq:3.25} with
		\eqref{eq:3.15}, and applying the
		Riesz--Thorin interpolation theorem,
		we obtain
		\begin{equation}
			\|T_R\|_{L^p\to L^p}
			\leq
			C_{n,D,p,\gamma}
			\|\Omega\|_q\|h\|_{\Delta_\gamma}
			(\kappa R^m)^{-\varepsilon\vartheta_p/q'},
			\label{eq:3.26}
		\end{equation}
		whenever $\kappa R^m\geq1$, where
		\begin{equation}
			\vartheta_p
			=
			2\min\left\{
			\frac1p,\frac1{p'}
			\right\}>0.
			\label{eq:3.27}
		\end{equation}
		
		Decompose
		\(
		T^{\mathrm{far}}
		=
		\sum_{\ell=0}^{\infty}
		T_{2^\ell\rho}.
		\)
		Therefore,
		\begin{equation}
			\begin{aligned}
				\|T^{\mathrm{far}}\|_{L^p\to L^p}
				&\leq
				C\|\Omega\|_q\|h\|_{\Delta_\gamma}
				\sum_{\ell=0}^{\infty}
				2^{-m\ell\varepsilon\vartheta_p/q'}\\
				&\leq
				C_{n,D,p,\gamma}
				q'\|\Omega\|_q\|h\|_{\Delta_\gamma}.
			\end{aligned}
			\label{eq:3.28}
		\end{equation}
	\end{proof}
	\section{Polynomial convolution operators}
	\label{sec:4}
	We first recall an essential estimate for rough
	convolution singular integrals. The following is
	the special case of the identity polynomial mapping
	in Theorem A of Sato \cite{Sato2010}.
	
	\begin{theorem}[\cite{Sato2010}]
		\label{thm:4.1}
		Let $n\geq2$, $1<p<\infty$, and
		$1<q,s\leq2$. Suppose that
		$\Omega\in L^q(\mathbb{S}^{n-1})$ satisfies
		\eqref{eq:1.1} and that
		\begin{equation}
			\|h\|_{\widetilde{\Delta}_s}
			=
			\sup_{j\in\mathbb{Z}}
			\left(
			\int_{2^j}^{2^{j+1}}
			|h(r)|^s\,\frac{dr}{r}
			\right)^{1/s}
			<\infty.
			\label{eq:4.1}
		\end{equation}
		Then the convolution singular integral
		\begin{equation}
			S_{\Omega,h}f(x)
			=
			\operatorname{p.v.}
			\int_{\mathbb{R}^n}
			K_{\Omega,h}(z)f(x-z)\,dz
			\label{eq:4.2}
		\end{equation}
		satisfies
		\begin{equation}
			\|S_{\Omega,h}f\|_p
			\leq
			\frac{C_{n,p}}{(q-1)(s-1)}
			\|\Omega\|_{L^q(\mathbb{S}^{n-1})}
			\|h\|_{\widetilde{\Delta}_s}
			\|f\|_p.
			\label{eq:4.3}
		\end{equation}
		The constant $C_{n,p}$ is independent of
		$q,s,\Omega,h$, and $f$.
	\end{theorem}
	
	The radial norm in \eqref{eq:4.1} is equivalent
	to the norm in \eqref{eq:1.3}. More precisely,
	\begin{equation}
		2^{-1/s}\|h\|_{\widetilde{\Delta}_s}
		\leq
		\|h\|_{\Delta_s}
		\leq
		4^{1/s}\|h\|_{\widetilde{\Delta}_s}.
		\label{eq:4.4}
	\end{equation}
	Thus, in subsequent applications, either
	definition of $\Delta_s$ may be used.
	
	We next recall two estimates from
	Al-Qassem, Cheng, and Pan
	\cite{AlQassemChengPan2014}.
	
	The first is Lemma 2.2 of that paper.
	
	\begin{lemma}[\cite{AlQassemChengPan2014}]
		\label{lem:4.2}
		Let $d\geq1$, and let
		\(
		\phi(t)=\sum_{j=0}^{d}a_jt^j
		\)
		be a real polynomial. Suppose that
		$0<\alpha<\beta\leq1$ and
		$\psi\in C^1([\alpha,\beta])$.
		For every $j_0\in\{1,\ldots,d\}$
		with $a_{j_0}\neq0$, one has
		\begin{equation}
			\begin{aligned}
				\left|
				\int_\alpha^\beta
				e^{i\phi(t)}\psi(t)\,dt
				\right|
				\leq 
				C|a_{j_0}|^{-1/d}
				\bigg(
				\sup_{\alpha\leq t\leq\beta}|\psi(t)|
				&
				+\int_\alpha^\beta|\psi'(t)|\,dt
				\bigg).
			\end{aligned}
			\label{eq:4.5}
		\end{equation}
		The constant $C$ is independent of
		$d,\alpha,\beta$, and all coefficients
		of $\phi$.
	\end{lemma}
	
	The second is Lemma 2.3 of
	\cite{AlQassemChengPan2014}.
	
	\begin{lemma}[\cite{AlQassemChengPan2014}]
		\label{lem:4.3}
		Let $d\geq1$, and let $Q$ be a nonzero
		real homogeneous polynomial of degree
		$d$ on $\mathbb{R}^n$ satisfying
		\begin{equation}
			\int_{\mathbb{S}^{n-1}}
			Q(\theta)\,d\sigma(\theta)=0.
			\label{eq:4.6}
		\end{equation}
		Set
		\begin{equation}
			\delta_d=
			\begin{cases}
				\dfrac{1}{2d}, & d \text{ even},\\[6pt]
				\dfrac{1}{4d}, & d \text{ odd}.
			\end{cases}
			\label{eq:4.7}
		\end{equation}
		Then
		\begin{equation}
			\sup_{t\in\mathbb{R}}
			\int_{\mathbb{S}^{n-1}}
			\frac{
				\|Q\|_{L^\infty(\mathbb{S}^{n-1})}^{\delta_d}
			}{
				|Q(\theta)-t|^{\delta_d}
			}
			\,d\sigma(\theta)
			\leq C,
			\label{eq:4.8}
		\end{equation}
		where $C$ is 
		independent of $Q$ and $d$.
	\end{lemma}

	For a real polynomial $Q$ on $\mathbb{R}^n$, define
	\begin{equation}
		S_{Q,\Omega,h}f(x)
		=
		\operatorname{p.v.}
		\int_{\mathbb{R}^n}
		e^{iQ(z)}
		K_{\Omega,h}(z)f(x-z)\,dz.
		\label{eq:4.9}
	\end{equation}
	
	The following  estimate will
	serve as the convolution base of our
	induction.
	
	\begin{proposition}
		\label{prop:4.4}
		Let $D\geq1$, $1<p<\infty$, and
		$1<\gamma<\infty$. 
		Suppose that
		$\Omega\in L^q(\mathbb{S}^{n-1})$
		satisfies \eqref{eq:1.1}, where
		$1<q\leq q_0=\min\{2,\gamma\}$, and that
		$h\in\Delta_\gamma$.
		Then
		\begin{equation}
			\sup_{\deg Q\leq D}
			\|S_{Q,\Omega,h}\|_{L^p\to L^p}
			\leq
			C_{n,D,p,\gamma}
			q'\|\Omega\|_q\|h\|_{\Delta_\gamma},
			\label{eq:4.10}
		\end{equation}
		where $q'=q/(q-1)$.
		
		The constant is independent of
		$q$ and all coefficients of $Q$.
	\end{proposition}
	
	\begin{proof}
		Write
		\(
		Q(z)=\sum_{k=0}^{D}Q_k(z),
		\)
		where $Q_k$ is homogeneous of
		degree $k$.
		
		The constant and linear terms are harmless. For even $k\geq2$,
		write
		\[
		Q_k(z)=\widetilde Q_k(z)+c_k|z|^k,
		\qquad
		c_k=\int_{\mathbb{S}^{n-1}}
		Q_k(\theta)\,d\sigma(\theta).
		\]
		For odd $k$, put
		$\widetilde Q_k=Q_k$.
		
		The radial factor
		\[
		\exp\left(
		i\sum_{\substack{2\leq k\leq D\\
				k\ {\rm even}}}c_kr^k
		\right)
		\]
		can be absorbed into $h$
		without changing its
		$\Delta_\gamma$ norm.
		
		We may therefore assume that
		\begin{equation}
			Q(z)=\sum_{k=2}^{D}Q_k(z),
			\qquad
			\int_{\mathbb{S}^{n-1}}
			Q_k(\theta)\,d\sigma(\theta)=0
			\quad (2\leq k\leq D).
			\label{eq:4.11}
		\end{equation}
		
		If $Q=0$, the conclusion follows
		from Theorem \ref{thm:4.1}, with
		$s=\min\{2,\gamma\}$.
		
		Suppose  that $Q\neq0$.
		Set
		\begin{equation}
			A_k=\|Q_k\|_{L^\infty(\mathbb{S}^{n-1})},
			\qquad
			\Lambda(R)=\max_{2\leq k\leq D}A_kR^k.
			\label{eq:4.12}
		\end{equation}
		
		There exists a unique $R_0>0$
		such that \(\Lambda(R_0)=1\).
		We split
		\[
		S_{Q,\Omega,h}
		=
		S_{Q,\Omega,h}^{\mathrm{loc}}
		+
		S_{Q,\Omega,h}^{\mathrm{far}},
		\]
		according as $|z|<R_0$ or
		$|z|\geq R_0$.

		Firstly we consider the local part. For $|z|<R_0$, we have
		\begin{equation}
			|e^{iQ(z)}-1|
			\leq
			\sum_{k=2}^{D}A_k|z|^k.
			\label{eq:4.13}
		\end{equation}
		
		Consequently,
		\begin{align}
			&\int_{|z|<R_0}
			|e^{iQ(z)}-1|
			|K_{\Omega,h}(z)|\,dz
			\nonumber\\
			&\qquad\leq
			C_n\|\Omega\|_1
			\sum_{k=2}^{D}
			A_k\int_0^{R_0}
			|h(r)|r^{k-1}\,dr
			\nonumber\\
			&\qquad\leq
			C_{n,D}\|\Omega\|_1
			\|h\|_{\Delta_\gamma}
			\sum_{k=2}^{D}A_kR_0^k
			\nonumber\\
			&\qquad\leq
			C_{n,D}\|\Omega\|_q
			\|h\|_{\Delta_\gamma}.
			\label{eq:4.14}
		\end{align}
		
		Since
		\(
		\|h\mathbf{1}_{(0,R_0)}\|_{\Delta_\gamma}
		\leq\|h\|_{\Delta_\gamma},
		\)
		Theorem \ref{thm:4.1} yields
		\begin{equation}
			\|S_{Q,\Omega,h}^{\mathrm{loc}}\|_{p\to p}
			\leq
			C_{n,D,p,\gamma}
			q'\|\Omega\|_q\|h\|_{\Delta_\gamma}.
			\label{eq:4.15}
		\end{equation}
		
		Now consider the far part. For $R\geq R_0$, define
		\begin{equation*}
			S_Rf(x)
			=
			\int_{R<|z|<2R}
			e^{iQ(z)}K_{\Omega,h}(z)f(x-z)\,dz.
		\end{equation*}
		
		We claim that
		\begin{equation}
			\|S_R\|_{2\to2}
			\leq
			C_{n,D,\gamma}
			\|\Omega\|_q\|h\|_{\Delta_\gamma}
			\Lambda(R)^{-\delta/(q'\tau)},
			\label{eq:4.16}
		\end{equation}
		where \(\delta=\frac{1}{4D},\,\tau=\max\{2,\gamma'\}\).

		To prove this, fix $R\geq R_0$
		and choose $k\in\{2,\ldots,D\}$
		such that
		\begin{equation}
			\Lambda(R)=A_kR^k.
			\label{eq:4.17}
		\end{equation}
		
		For $\xi\in\mathbb{R}^n$, set
		\begin{equation*}
			F_\xi(r)
			=
			\int_{\mathbb{S}^{n-1}}
			\Omega(\theta)
			e^{i[Q(r\theta)-r\xi\cdot\theta]}
			\,d\sigma(\theta).
		\end{equation*}
		By expanding the square, 
		\begin{align}
			&\int_R^{2R}|F_\xi(r)|^2
			\frac{dr}{r}
			\nonumber\\
			&=
			\iint_{\mathbb{S}^{n-1}\times
				\mathbb{S}^{n-1}}
			\Omega(\theta)\overline{\Omega(\varphi)}
			\nonumber\\
			&\quad\times
			\int_R^{2R}
			e^{i[Q(r\theta)-Q(r\varphi)
				-r\xi\cdot(\theta-\varphi)]}
			\frac{dr}{r}\,
			d\sigma(\theta)d\sigma(\varphi).
			\label{eq:4.18}
		\end{align}
		
		After the change of variables
		$r=2Rt$, the inner integral
		is a polynomial oscillatory
		integral over $[1/2,1]$ as in \eqref{eq:4.5}.
		Its coefficient of $t^k$ is
		\(
		(2R)^k
		\bigl(Q_k(\theta)-Q_k(\varphi)\bigr).
		\)
		By Lemma \ref{lem:4.2} and the
		trivial bound,
		\begin{align}
			&\left|
			\int_R^{2R}
			e^{i[Q(r\theta)-Q(r\varphi)
				-r\xi\cdot(\theta-\varphi)]}
			\frac{dr}{r}
			\right|
			\leq
			C_D
			\min\left\{
			1,
			\left(
			\Lambda(R)
			\frac{|Q_k(\theta)-Q_k(\varphi)|}{A_k}
			\right)^{-1/D}
			\right\}.
			\label{eq:4.19}
		\end{align}
		
		By Lemma \ref{lem:4.3},
		the cancellation condition
		for $Q_k$ in \eqref{eq:4.6},
		and $\delta\leq\delta_k$,
		\begin{equation}
			\sup_{t\in\mathbb{R}}
			\int_{\mathbb{S}^{n-1}}
			\left(
			\frac{A_k}{|Q_k(\theta)-t|}
			\right)^\delta
			\,d\sigma(\theta)
			\leq C_{n,D}.
			\label{eq:4.20}
		\end{equation}
		
		Chebyshev's inequality and
		H\"older's inequality imply that,
		for $u>0$,
		\begin{equation}
			\begin{aligned}
				\sup_{t\in\mathbb{R}}
				\int_{\{|Q_k(\theta)-t|<uA_k\}}
				|\Omega(\theta)|\,d\sigma(\theta)
				\leq
				C_{n,D}\|\Omega\|_q
				u^{\delta/q'}.
			\end{aligned}
			\label{eq:4.21}
		\end{equation}
		
		Since
		\(
		\frac{\delta}{q'}<\frac1D,
		\)
		a dyadic decomposition of the
		sets
		\[
		\begin{aligned}
			&E_0\coloneqq \left\{\theta:
			\Lambda(R)\frac{|Q_k(\theta)-t|}{A_k}
			<
			1
			\right\},\\
			&E_j\coloneqq\left\{\theta:
			2^{j-1}\Lambda(R)^{-1}
			\leq
			\frac{|Q_k(\theta)-t|}{A_k}
			<
			2^{j}\Lambda(R)^{-1}
			\right\},\quad j\ge 1,
		\end{aligned}
		\]
		and \eqref{eq:4.21} give
		\begin{equation}
			\begin{aligned}
				&\sup_{t\in\mathbb{R}}
				\int_{\mathbb{S}^{n-1}}
				|\Omega(\theta)|
				\min\left\{
				1,
				\left(
				\Lambda(R)
				\frac{|Q_k(\theta)-t|}{A_k}
				\right)^{-1/D}
				\right\}
				\,d\sigma(\theta)\\
				&\qquad\leq
				C_{n,D}\|\Omega\|_q
				\Lambda(R)^{-\delta/q'}.
			\end{aligned}
			\label{eq:4.22}
		\end{equation}
		The constant in \eqref{eq:4.22}
		is uniform for $1<q\leq q_0$.
		
		Combining \eqref{eq:4.18},
		\eqref{eq:4.19}, and
		\eqref{eq:4.22}, we obtain
		\begin{equation}
			\sup_{\xi\in\mathbb{R}^n}
			\int_R^{2R}|F_\xi(r)|^2\frac{dr}{r}
			\leq
			C_{n,D}\|\Omega\|_q^2
			\Lambda(R)^{-\delta/q'}.
			\label{eq:4.23}
		\end{equation}
		
		On the other hand,
		\begin{equation}
			|F_\xi(r)|\leq\|\Omega\|_1
			\leq\|\Omega\|_q,
			\label{eq:4.24}
		\end{equation}
		and
		\begin{equation*}
			\left(
			\int_R^{2R}|h(r)|^\gamma
			\frac{dr}{r}
			\right)^{1/\gamma}
			\leq
			C_\gamma\|h\|_{\Delta_\gamma}.
		\end{equation*}
		
		H\"older's inequality, 
		\eqref{eq:4.23} and
		\eqref{eq:4.24}, yield
		\begin{align}
			\sup_{\xi\in\mathbb{R}^n}
			\left|
			\int_R^{2R}h(r)F_\xi(r)\frac{dr}{r}
			\right|
			&\leq
			C_{n,D,\gamma}
			\|\Omega\|_q\|h\|_{\Delta_\gamma}
			\Lambda(R)^{-\delta/(q'\tau)}.
			\label{eq:4.25}
		\end{align}
		
		By Plancherel's theorem,
		\eqref{eq:4.25} proves
		\eqref{eq:4.16}.
		
		Finally, Minkowski's convolution inequality gives
		\begin{equation}
			\|S_R\|_{1\to1}
			+
			\|S_R\|_{\infty\to\infty}
			\leq
			C_{n,\gamma}
			\|\Omega\|_q\|h\|_{\Delta_\gamma}.
			\label{eq:4.26}
		\end{equation}
		
		Interpolating \eqref{eq:4.16}
		with \eqref{eq:4.26}, we obtain
		\begin{equation}
			\|S_R\|_{p\to p}
			\leq
			C_{n,D,p,\gamma}
			\|\Omega\|_q\|h\|_{\Delta_\gamma}
			\Lambda(R)^{
				-\delta\vartheta_p/(q'\tau)},
			\label{eq:4.27}
		\end{equation}
		where $\vartheta_p$ is defined
		in \eqref{eq:3.27}.
		
		Therefore
		\begin{align}
			\|S_{Q,\Omega,h}^{\mathrm{far}}\|_{p\to p}
			&\leq
			C\|\Omega\|_q\|h\|_{\Delta_\gamma}
			\sum_{j=0}^{\infty}
			2^{-2j\delta\vartheta_p/(q'\tau)}
			\nonumber\\
			&\leq
			C_{n,D,p,\gamma}
			q'\|\Omega\|_q\|h\|_{\Delta_\gamma}.
			\label{eq:4.28}
		\end{align}
		
		Combining \eqref{eq:4.15} and
		\eqref{eq:4.28} proves
		\eqref{eq:4.10}.
	\end{proof}
	\section{Uniform estimates for quadratic phases}
	\label{sec:5}
	
	We establish the quadratic base of the induction
	while allowing an additional convolution polynomial
	of arbitrary prescribed degree.
	
	We first record a consequence of Folland's
	$L^2$ estimate for twisted convolution~\cite{Folland1989}.
	
	\begin{lemma}
		\label{lem:5.1}
		Let
		\[
		J=
		\begin{pmatrix}
			0&1\\
			-1&0
		\end{pmatrix},
		\qquad a>0,
		\]
		and define the twisted convolution operator
		\begin{equation}
			\mathcal{W}_a(g)f(s)
			=
			\int_{\mathbb{R}^2}
			e^{-ia s^TJu}g(u)f(s-u)\,du.
			\label{eq:5.1}
		\end{equation}
		
		For every $1\leq q\leq2$,
		\begin{equation}
			\|\mathcal{W}_a(g)\|_{L^2(\mathbb{R}^2)
				\to L^2(\mathbb{R}^2)}
			\leq
			C a^{-1/q'}\|g\|_{L^q(\mathbb{R}^2)},
			\label{eq:5.2}
		\end{equation}
		where  $C$ is
		independent of $a,q$, and $g$.
	\end{lemma}
	
	\begin{proof}
		For $q=1$, the assertion follows
		from Young's inequality, since
		\[
		|\mathcal{W}_a(g)f(s)|
		\leq (|g|*|f|)(s).
		\]
		In particular,
		\(
		\|\mathcal{W}_a(g)f\|_2
		\leq \|g\|_1\|f\|_2.
		\)
		
		For $q=2$, we first consider $a=\pi$.
		With $[u,s]=u^TJs=-s^TJu$, we have
		\[
		\mathcal{W}_{\pi}(g)f(s)
		=
		\int_{\mathbb{R}^2}
		e^{\pi i[u,s]}g(u)f(s-u)\,du
		=(g\mathbin{\natural}f)(s),
		\]
		where $\natural$ denotes the twisted convolution introduced by Folland
		in~\cite[Eq.~(1.32), p.~26]{Folland1989}.
		By~\cite[Proposition~1.33, p.~27]{Folland1989},
		\[
		\|\mathcal{W}_{\pi}(g)f\|_2
		\leq \|g\|_2\|f\|_2.
		\]
		
		For arbitrary $a>0$, set
		\[
		\lambda=\left(\frac{\pi}{a}\right)^{1/2},
		\qquad G(v)=g(\lambda v),
		\qquad F(v)=f(\lambda v).
		\]
		Since $a\lambda^2=\pi$, by a change of variables
		in \eqref{eq:5.1} we have
		\[
		\begin{aligned}
			(\mathcal{W}_a(g)f)(\lambda s)
			=\lambda^2\int_{\mathbb{R}^2}
			e^{-i\pi s^TJv}G(v)F(s-v)\,dv
			=\lambda^2\mathcal{W}_{\pi}(G)F(s).
		\end{aligned}
		\]
		Taking $L^2$ norms and using
		$\|G\|_2=\lambda^{-1}\|g\|_2$ and
		$\|F\|_2=\lambda^{-1}\|f\|_2$, we obtain
		\[
		\begin{aligned}
			\lambda^{-1}\|\mathcal{W}_a(g)f\|_2
			\leq \lambda^2\|G\|_2\|F\|_2
			=\|g\|_2\|f\|_2.
		\end{aligned}
		\]
		Consequently,
		\begin{equation}
			\|\mathcal{W}_a(g)\|_{2\to2}
			\leq
			\left(\frac{\pi}{a}\right)^{1/2}
			\|g\|_2.
			\label{eq:5.3}
		\end{equation}
		
		For fixed $f\in L^2(\mathbb{R}^2)$,
		we interpolate the two estimates for the linear map
		$g\mapsto\mathcal{W}_a(g)f$.
		By the Riesz--Thorin interpolation theorem,
		with $1/q=1-\theta/2$, we obtain
		\[
		\|\mathcal{W}_a(g)f\|_2
		\leq
		\left(\frac{\pi}{a}\right)^{1/q'}
		\|g\|_q\|f\|_2,
		\]
		since $\theta/2=1/q'$.
	\end{proof}
	
	We now establish the required
	quadratic estimate.
	
	\begin{proposition}
		\label{prop:5.2}
		Let $D\geq2$, $1<p<\infty$, and
		$1<\gamma<\infty$.
		Suppose that
		$\Omega\in L^q(\mathbb{S}^{n-1})$
		satisfies \eqref{eq:1.1}, where
		$1<q\leq\min\{2,\gamma\}$,
		and that $h\in\Delta_\gamma$.
		
		Let $P_2(x,y)$ be any real polynomial
		of total degree at most two, and let
		$Q(z)$ be any real polynomial of degree
		at most $D$.
		
		Then
		\begin{equation}
			\begin{aligned}
				&\left\|
				\operatorname{p.v.}
				\int_{\mathbb{R}^n}
				e^{i[P_2(x,y)+Q(x-y)]}
				K_{\Omega,h}(x-y)f(y)\,dy
				\right\|_p\\
				&\qquad\leq
				C_{n,D,p,\gamma}
				q'\|\Omega\|_q
				\|h\|_{\Delta_\gamma}\|f\|_p.
			\end{aligned}
			\label{eq:5.4}
		\end{equation}
		
		The constant is independent of $q$
		and all coefficients of $P_2$ and $Q$.
	\end{proposition}
	
	\begin{proof}
		Every real quadratic polynomial admits
		a decomposition
		\begin{equation}
			P_2(x,y)
			=
			F(x)+G(y)+Q_2(x-y)+x^TAy,
			\label{eq:5.5}
		\end{equation}
		where $F,G,Q_2$ are real
		polynomials of degree at most two
		and $A$ is a real skew-symmetric
		matrix.
		
		Indeed, collecting the terms depending only on $x$,
		those depending only on $y$, and the mixed terms,
		we may write
		\[
		P_2(x,y)=F_0(x)+G_0(y)+x^TBy,
		\]
		where $B=(b_{ij})$ is a real matrix.
		Writing
		\[
		B=S+A,\qquad
		S=\frac{B+B^T}{2},\qquad
		A=\frac{B-B^T}{2},
		\]
		we have $S^T=S$ and $A^T=-A$.
		Since
		\[
		2x^TSy
		=
		x^TSx+y^TSy-(x-y)^TS(x-y),
		\]
		we obtain \eqref{eq:5.5} by setting
		\[
		\begin{aligned}
			F(x)&=F_0(x)+\tfrac12 x^TSx,\\
			G(y)&=G_0(y)+\tfrac12 y^TSy,\\
			Q_2(z)&=-\tfrac12 z^TSz.
		\end{aligned}
		\]
		
		Multiplication by $e^{iF(x)}$
		and $e^{iG(y)}$ does not affect
		the $L^p$ operator norm.
		Absorbing $Q_2$ into $Q$, we are
		reduced to the phase
		\[
		Q(x-y)+x^TAy,
		\qquad A^T=-A.
		\]
		
		Since
		$x^TAx=0$, it suffices to study
		\begin{equation}
			T_Af(x)
			=
			\operatorname{p.v.}
			\int_{\mathbb{R}^n}
			e^{iQ(z)-ix^TAz}
			K_{\Omega,h}(z)f(x-z)\,dz.
			\label{eq:5.6}
		\end{equation}
		
		If $A=0$, the conclusion follows
		directly from Proposition
		\ref{prop:4.4}.
		
		Suppose that $A\neq0$, and set
		\(
		a=\|A\|_{\mathrm{op}},
		\,
		\rho=a^{-1/2}.
		\)
		We split
		\[
		T_A=T_A^{\mathrm{loc}}+
		T_A^{\mathrm{far}},
		\]
		according as $|z|<\rho$
		or $|z|\geq\rho$.
		
		For the far part, let
		\begin{equation}
			T_{A,R}f(x)
			=
			\int_{R<|z|<2R}
			e^{iQ(z)-ix^TAz}
			K_{\Omega,h}(z)f(x-z)\,dz,\quad R>0. 
			\label{eq:5.7}
		\end{equation}
		
		We claim that
		\begin{equation}
			\|T_{A,R}\|_{2\to2}
			\leq
			C_{n,\gamma}
			\|\Omega\|_q\|h\|_{\Delta_\gamma}
			(aR^2)^{-1/q'}.
			\label{eq:5.8}
		\end{equation}
		
		Write $A=(a_{ij})$ and set
		$\alpha=\max_{1\leq i,j\leq n}|a_{ij}|$.
		By the Cauchy--Schwarz inequality,
		\begin{equation}
			\alpha\leq a=\|A\|_{\mathrm{op}}
			\leq\left(\sum_{i,j=1}^n|a_{ij}|^2\right)^{1/2}
			\leq n\alpha.
			\label{eq:5.9}
		\end{equation}
		
		Put
		\begin{equation}
			g_R(z)
			=
			e^{iQ(z)}K_{\Omega,h}(z)
			\mathbf{1}_{\{R<|z|<2R\}}.
			\label{eq:5.10}
		\end{equation}
		
		We shall prove by induction on $n\geq2$ that,
		for every nonzero real skew-symmetric matrix $A$
		and every $g\in L^q(\mathbb{R}^n)$, $1\leq q\leq2$,
		vanishing outside $B(0,2R)$,
		\[
		\mathcal{T}_A(g)f(x)
		=\int_{\mathbb{R}^n}
		e^{-ix^TAz}g(z)f(x-z)\,dz
		\]
		satisfies
		\[
		\|\mathcal{T}_A(g)f\|_2
		\leq
		C_n\left(\frac{R^{n-2}}{\alpha}\right)^{1/q'}
		\|g\|_q\|f\|_2,
		\]
		with $C_n$ independent of $q$.
		
		For $n=2$, we have $A=\pm\alpha J$,
		and the assertion follows from Lemma \ref{lem:5.1},
		using complex conjugation if necessary.
		
		Suppose now that the assertion holds in dimension
		$n-1$, where $n\geq3$.
		Choose $i,j$ such that $|a_{ij}|=\alpha$
		and fix $k\notin\{i,j\}$.
		Let $s=x_k$, $t=z_k$, and let $x',z'\in\mathbb{R}^{n-1}$
		be obtained from $x$ and $z$, respectively, by deleting
		the $k$-th coordinate.
		Let $B$ be the matrix obtained from $A$ by deleting
		its $k$-th row and column, and let $b$ denote
		the deleted column with its diagonal entry omitted.
		Then $B$ is skew-symmetric and
		\[
		\max_{\ell,m}|B_{\ell m}|=\alpha,
		\qquad
		x^TAz=x'^TBz'+t\,b\cdot x'-s\,b\cdot z'.
		\]
		
		For $s,t\in\mathbb{R}$, let $f_s$ and $g_t$
		denote the slices of $f$ and $g$ obtained by fixing
		the $k$-th coordinate at $s$ and $t$, respectively.
		By Fubini's theorem,
		\begin{equation}
			\begin{aligned}
				\mathcal{T}_A(g)f_s(x')
				=\int_{\mathbb{R}}e^{-itb\cdot x'}
				\,\bigl[\mathcal{T}_B(e^{isb\cdot(\,\cdot\,)}g_t)
				f_{s-t}\bigr](x')\,dt.
			\end{aligned}
			\label{eq:5.11}
		\end{equation}
		For almost every $t$, the function $g_t$
		belongs to $L^q(\mathbb{R}^{n-1})$ and vanishes
		outside the ball of radius $2R$.
		Since multiplication by the exponential factors
		does not change the relevant norms,
		Minkowski's inequality and the induction hypothesis give
		\[
		\begin{aligned}
			\|(\mathcal{T}_A(g)f_s)(\,\cdot\,)\|_{L^2(\mathbb{R}^{n-1})}
			\leq C_{n-1}\left(\frac{R^{n-3}}{\alpha}\right)^{1/q'}
			\,\int_{\mathbb{R}}
			\|g_t\|_q\|f_{s-t}\|_2\,dt.
		\end{aligned}
		\]
		Taking the $L^2$ norm with respect to $s$
		and applying Young's inequality on $\mathbb{R}$,
		we obtain
		\begin{equation}
			\|\mathcal{T}_A(g)f\|_2
			\leq C_{n-1}\left(\frac{R^{n-3}}{\alpha}\right)^{1/q'}
			\left(\int_{\mathbb{R}}\|g_t\|_q\,dt\right)\|f\|_2.
			\label{eq:5.12}
		\end{equation}
		
		Since $g_t=0$ for almost every $|t|\geq2R$,
		H\"older's inequality gives
		\begin{equation}
			\begin{aligned}
				\int_{\mathbb{R}}\|g_t\|_q\,dt
				\leq (4R)^{1/q'}
				\left(\int_{\mathbb{R}}\|g_t\|_q^q\,dt\right)^{1/q}
				=(4R)^{1/q'}\|g\|_q.
			\end{aligned}
			\label{eq:5.13}
		\end{equation}
		Combining \eqref{eq:5.12} and \eqref{eq:5.13},
		we obtain
		\[
		\|\mathcal{T}_A(g)f\|_2
		\leq C_n\left(\frac{R^{n-2}}{\alpha}\right)^{1/q'}
		\|g\|_q\|f\|_2,
		\]
		which completes the induction, with $C_n$
		independent of $q$, since $4^{1/q'}\leq2$.
		
		Applying this estimate to $g=g_R$
		and using \eqref{eq:5.9}, we obtain
		\[
		\|T_{A,R}\|_{2\to2}
		\leq C_n\left(\frac{R^{n-2}}{a}\right)^{1/q'}
		\|g_R\|_q,
		\]
		where we have used $n^{1/q'}\leq\sqrt{n}$.
		
		By polar coordinates and
		$q\leq\gamma$,
		\[
		\begin{aligned}
			\|g_R\|_q^q
			&=\|\Omega\|_q^q
			\int_R^{2R}|h(r)|^q r^{-n(q-1)}\,\frac{dr}{r}\\
			&\leq R^{-n(q-1)}\|\Omega\|_q^q
			\frac{1}{R}\int_R^{2R}|h(r)|^q\,dr.
		\end{aligned}
		\]
		The definition of $\Delta_\gamma$ and H\"older's inequality
		give
		\begin{equation}
			\|g_R\|_q
			\leq
			C_{n,\gamma}
			R^{-n/q'}
			\|\Omega\|_q\|h\|_{\Delta_\gamma}.
			\label{eq:5.14}
		\end{equation}
		Consequently,
		\[
		\begin{aligned}
			\|T_{A,R}\|_{2\to2}
			&\leq
			Ca^{-1/q'}R^{(n-2)/q'}
			R^{-n/q'}
			\|\Omega\|_q\|h\|_{\Delta_\gamma}\\
			&=
			C(aR^2)^{-1/q'}
			\|\Omega\|_q\|h\|_{\Delta_\gamma},
		\end{aligned}
		\]
		which proves \eqref{eq:5.8}.
		
		On the other hand, Young's inequality
		gives
		\begin{equation}
			\|T_{A,R}\|_{1\to1}
			+
			\|T_{A,R}\|_{\infty\to\infty}
			\leq
			C_{n,\gamma}
			\|\Omega\|_q\|h\|_{\Delta_\gamma}.
			\label{eq:5.15}
		\end{equation}
		
		Interpolating with \eqref{eq:5.8},
		we obtain
		\begin{equation}
			\|T_{A,R}\|_{p\to p}
			\leq
			C_{n,p,\gamma}
			\|\Omega\|_q\|h\|_{\Delta_\gamma}
			(aR^2)^{-\vartheta_p/q'},
			\label{eq:5.16}
		\end{equation}
		where $\vartheta_p$ is given
		by \eqref{eq:3.27}.
		
		Since $a\rho^2=1$, summing
		over $R=2^j\rho$ gives
		\begin{align}
			\|T_A^{\mathrm{far}}\|_{p\to p}
			&\leq
			C\|\Omega\|_q\|h\|_{\Delta_\gamma}
			\sum_{j=0}^{\infty}
			2^{-2j\vartheta_p/q'}
			\nonumber\\
			&\leq
			C_{n,p,\gamma}
			q'\|\Omega\|_q\|h\|_{\Delta_\gamma}.
			\label{eq:5.17}
		\end{align}

		Next, we treat the local part by arguing as in the proof of Proposition \ref{prop:3.2}. Partition $\mathbb{R}^n$ into
		half-open cubes $Q$ of side length
		$\rho$. For each cube, let $c$
		denote its center and set
		\(
		Q^*=c+\rho[-2,2]^n.
		\)
		
		We add and subtract \(e^{-ic^TAz}\). For $x\in Q$ and $|z|<\rho$, we have
		\begin{equation}
			\begin{aligned}
				|e^{-ix^TAz}-e^{-ic^TAz}|
				\leq |(x-c)^TAz|
				\leq C_n a\rho|z|.
			\end{aligned}
			\label{eq:5.18}
		\end{equation}
		
		Consequently, the  result from subtracting \(e^{-ic^TAz}\) is
		dominated by convolution
		with the nonnegative function
		\begin{equation*}
			H(z)
			=
			C_na\rho|z|
			|K_{\Omega,h}(z)|
			\mathbf{1}_{|z|<\rho}.
		\end{equation*}
		Notice that
		\begin{align}
			\|H\|_1
			&\leq
			C_na\rho\|\Omega\|_1
			\int_0^\rho|h(r)|\,dr
			\nonumber\\
			&\leq
			C_na\rho^2
			\|\Omega\|_1\|h\|_{\Delta_\gamma}
			\nonumber\\
			&=
			C_n\|\Omega\|_1\|h\|_{\Delta_\gamma}.
			\label{eq:5.19}
		\end{align}
		
		The remaining part on  $Q$
		is
		\begin{equation}
			\mathbf{1}_Q(x)
			\operatorname{p.v.}
			\int_{|z|<\rho}
			e^{i[Q(z)-c^TAz]}
			K_{\Omega,h}(z)f(x-z)\,dz.
			\label{eq:5.20}
		\end{equation}
		
		This is a polynomial convolution
		operator of the form \eqref{eq:4.9} restricted to $Q$, whose phase has degree
		at most $D$.
		Furthermore, for $x\in Q$,
		the restriction $|z|<\rho$
		implies $x-z\in Q^*$.
		Thus we may replace $f$ by $f\mathbf{1}_{Q^*}$
		in \eqref{eq:5.20}.
		
		By Proposition \ref{prop:4.4},
		with the radial function
		$h\mathbf{1}_{(0,\rho)}$,
		the $L^p$ norm of \eqref{eq:5.20} is bounded by
		\begin{equation}
			C_{n,D,p,\gamma}
			q'\|\Omega\|_q
			\|h\|_{\Delta_\gamma}\|f\mathbf{1}_{Q^*}\|_p,
			\label{eq:5.21}
		\end{equation}
		uniformly in the cube center $c$.
		
		Since the cubes $Q$ are disjoint and the enlarged
		cubes $Q^*$ have uniformly bounded overlap,
		we have
		\[
		\sum_Q\|f\mathbf{1}_{Q^*}\|_p^p
		\leq C_n\|f\|_p^p.
		\]
		Consequently, 
		\begin{equation}
			\|T_A^{\mathrm{loc}}\|_{p\to p}
			\leq
			C_{n,D,p,\gamma}
			q'\|\Omega\|_q\|h\|_{\Delta_\gamma}.
			\label{eq:5.22}
		\end{equation}
		
		Combining \eqref{eq:5.17} and
		\eqref{eq:5.22} proves
		\eqref{eq:5.4}.
	\end{proof}
	\section{Induction on the degree of the polynomial phase}
	\label{sec:6}
	
	We now establish the  estimate
	that constitutes the main part of the proof
	of Theorem \ref{thm:1.1}.
	
	Fix an integer $D\geq2$. We prove the
	following strengthened assertion.
	
	\begin{proposition}
		\label{prop:6.1}
		Let $1<p<\infty$, $1<\gamma<\infty$,
		and $1<q\leq\min\{2,\gamma\}$.
		Suppose that
		$\Omega\in L^q(\mathbb{S}^{n-1})$
		satisfies \eqref{eq:1.1}, and that
		$h\in\Delta_\gamma$.
		Then, for every pair of real
		polynomials $P(x,y)$ and $Q(z)$
		satisfying
		\(
		\deg P,\, \deg Q\leq D,
		\)
		the operator
		\begin{equation}
			\mathcal{T}_{P,Q}f(x)
			=
			\operatorname{p.v.}
			\int_{\mathbb{R}^n}
			e^{i[P(x,y)+Q(x-y)]}
			K_{\Omega,h}(x-y)f(y)\,dy
			\label{eq:6.1}
		\end{equation}
		satisfies
		\begin{equation}
			\|\mathcal{T}_{P,Q}f\|_p
			\leq
			C_{n,D,p,\gamma}
			q'\|\Omega\|_q
			\|h\|_{\Delta_\gamma}\|f\|_p.
			\label{eq:6.2}
		\end{equation}
		The constant is independent of
		$q$ and of all coefficients of
		$P$ and $Q$.
	\end{proposition}
	
	\begin{proof}
		For $2\leq m\leq D$, let
		$\mathcal{A}_m$ denote the assertion
		that \eqref{eq:6.2} holds whenever
		\(
		\deg P\leq m,\, \deg Q\leq D,
		\)
		with a constant depending only on
		$n,D,p$, and $\gamma$.
		We prove $\mathcal{A}_m$ by induction
		on $m$.
		
		The initial case $\mathcal{A}_2$
		is precisely Proposition
		\ref{prop:5.2}.
		
		Suppose that $3\leq m\leq D$
		and that $\mathcal{A}_{m-1}$
		has been established.
		
		Let $P$ be a real polynomial
		of degree at most $m$, and let
		$Q$ be a real polynomial of
		degree at most $D$.
		
		We may assume that $\deg P=m$,
		since otherwise the conclusion
		follows from the induction hypothesis. Let
		\begin{equation}
			P(x,y)=P_m(x,y)+P_{<m}(x,y),
			\label{eq:6.3}
		\end{equation}
		where $P_m$ is homogeneous of
		degree $m$ and
		$\deg P_{<m}\leq m-1$.
		
		By Proposition \ref{prop:2.2},
		\begin{equation}
			P_m=E_m+R_m,
			\qquad
			E_m\in\mathcal{E}_m,
			\quad
			R_m\in\mathcal{E}_m^\perp.
			\label{eq:6.4}
		\end{equation}
		
		By the definition of $\mathcal{E}_m$,
		there exist homogeneous polynomials
		$F_m,G_m,Q_m$ of degree $m$ such that
		\[
		E_m(x,y)
		=
		F_m(x)+G_m(y)+Q_m(x-y).
		\]
		
		The factors $e^{iF_m(x)}$ and
		$e^{iG_m(y)}$ do not affect \(L^p\) boundedness.
		Absorbing $Q_m$ into $Q$, we
		are reduced to the phase
		\begin{equation}
			\Theta(x,y)
			=
			R_m(x,y)+P_{<m}(x,y)
			+\widetilde Q(x-y),
			\label{eq:6.5}
		\end{equation}
		where
		\(
		\widetilde Q=Q+Q_m,
		\,
		\deg\widetilde Q\leq D.
		\)
		
		If $R_m=0$, the induction
		hypothesis $\mathcal{A}_{m-1}$
		applies immediately.
		
		Suppose therefore that $R_m\neq0$.
		Set
		\begin{equation}
			\kappa=\|R_m\|_{\mathcal{V}_m},
			\qquad
			\rho=\kappa^{-1/m}.
			\label{eq:6.6}
		\end{equation}
		
		Split the operator associated
		with $\Theta$ as
		\[
		T_\Theta
		=
		T_\Theta^{\mathrm{loc}}
		+
		T_\Theta^{\mathrm{far}},
		\]
		according as $|x-y|<\rho$
		or $|x-y|\geq\rho$.
		
		Firstly, since $\Theta$ has exactly the
		form required in Proposition
		\ref{prop:3.3}, we obtain
		\begin{equation}
			\|T_\Theta^{\mathrm{far}}f\|_p
			\leq
			C_{n,D,p,\gamma}
			q'\|\Omega\|_q
			\|h\|_{\Delta_\gamma}\|f\|_p.
			\label{eq:6.7}
		\end{equation}
		
		On the other hand, partition $\mathbb{R}^n$ into
		half-open cubes $Q$ of side
		length $\rho$. For each cube,
		let $c$ denote its center and set
		\(
		Q^*
		=
		c+\rho[-2,2]^n.
		\)
		
		Since $R_m$ is homogeneous of
		degree $m$, its Taylor expansion
		about $(c,c)$ gives the exact identity
		\begin{equation}
			R_m(x,y)
			=
			L_c(x,y)+R_m(x-c,y-c),
			\label{eq:6.8}
		\end{equation}
		where $L_c$ is a real polynomial
		of degree at most $m-1$.
		
		Define
		\begin{equation}
			\begin{aligned}
				U_c(x)&=R_m(x-c,x-c),\\
				E_c(x,y)&=
				R_m(x-c,y-c)-R_m(x-c,x-c).
			\end{aligned}
			\label{eq:6.9}
		\end{equation}
		
		Then
		\begin{equation}
			R_m(x,y)
			=
			L_c(x,y)+U_c(x)+E_c(x,y).
			\label{eq:6.10}
		\end{equation}
		
		Notice that 
		\begin{equation}
			|\nabla_y R_m(x,y)|
			\leq C_{n,m}\|R_m\|_{\mathcal{V}_m}\,|(x,y)|^{m-1}.
			\label{eq:6.11}
		\end{equation}
		Indeed, writing
		\(
		R_m(x,y)=\sum_{|\alpha|+|\beta|=m}
		a_{\alpha\beta}x^\alpha y^\beta,
		\)
		and observing that
		\[
		|\nabla_y(x^\alpha y^\beta)|
		\leq m|(x,y)|^{m-1},
		\]
		we obtain
		\[
		\begin{aligned}
			|\nabla_y R_m(x,y)|
			&\leq m|(x,y)|^{m-1}
			\sum_{|\alpha|+|\beta|=m}|a_{\alpha\beta}|\\
			&\leq C_{n,m}\|R_m\|_{\mathcal{V}_m}\,|(x,y)|^{m-1},
		\end{aligned}
		\]
		where the last inequality follows from the equivalence
		of norms on the finite-dimensional space
		$\mathcal{V}_m(\mathbb{R}^{2n})$.
		For $x\in Q$ and $|x-y|<\rho$,
		we have
		\[
		|x-c|\leq C_n\rho,
		\qquad
		|y-c|\leq C_n\rho.
		\]
		
		By the mean-value theorem  and \eqref{eq:6.11} we obtain
		\begin{equation}
			|E_c(x,y)|
			\leq
			C_{n,m}\kappa\rho^{m-1}|x-y|.
			\label{eq:6.12}
		\end{equation}
		
		We now compare $T_\Theta^{\mathrm{loc}}$
		with the operators obtained by
		 adding and subtracting 
		\[e^{i\left[L_c(x,y)+P_{<m}(x,y)+U_c(x)+\tilde{Q}(x-y)\right]}\]
		on each cube.
		
		Firstly, the error is pointwise dominated
		by convolution with
		\begin{equation}
			H_\rho(z)
			=
			C_{n,m}\kappa\rho^{m-1}
			|z|\,|K_{\Omega,h}(z)|
			\mathbf{1}_{\{|z|<\rho\}}.
			\label{eq:6.13}
		\end{equation}
		
		By polar coordinates and
		H\"older's inequality,
		\begin{align}
			\|H_\rho\|_1
			&\leq
			C_{n,m}\kappa\rho^{m-1}
			\|\Omega\|_1
			\int_0^\rho|h(r)|\,dr
			\nonumber\\
			&\leq
			C_{n,m,\gamma}\kappa\rho^m
			\|\Omega\|_1\|h\|_{\Delta_\gamma}
			\nonumber\\
			&=
			C_{n,m,\gamma}
			\|\Omega\|_1\|h\|_{\Delta_\gamma}.
			\label{eq:6.14}
		\end{align}
		
		Here we used
		$\kappa\rho^m=1$.
		Young's inequality therefore
		controls the error uniformly
		on $L^p(\mathbb{R}^n)$.
		
		On the other hand, for $x\in Q$, the principal  term equals
		\begin{equation}
			\begin{aligned}
				e^{iU_c(x)}
				\operatorname{p.v.}
				\int_{|x-y|<\rho}
				e^{i[P_{<m}(x,y)+L_c(x,y)]}
				e^{i\widetilde Q(x-y)}
				K_{\Omega,h}(x-y)f(y)\,dy.
			\end{aligned}
			\label{eq:6.15}
		\end{equation}
		
		Observe that
		\begin{equation}
			\deg(P_{<m}+L_c)\leq m-1,
			\qquad
			\deg\widetilde Q\leq D.
			\label{eq:6.16}
		\end{equation}
		
		Moreover, multiplication by
		$e^{iU_c(x)}$ preserves the
		$L^p$ norm.
		
		For $x\in Q$ and
		$|x-y|<\rho$, we have $y\in Q^*$.
		Consequently, the induction hypothesis gives
		\begin{equation}
			\begin{aligned}
				\left\|
				\mathbf{1}_Q
				T_{P_{<m}+L_c+\widetilde Q,\,
					\Omega,h_\rho}
				(f\mathbf{1}_{Q^*})
				\right\|_p
				\leq
				C_{n,D,p,\gamma}
				q'\|\Omega\|_q
				\|h\|_{\Delta_\gamma}
				\|f\mathbf{1}_{Q^*}\|_p,
			\end{aligned}
			\label{eq:6.17}
		\end{equation}
		where \(h_{\rho}(|z|)=h(|z|)\,\mathbf{1}_{\{|z|<\rho\}}\). Therefore,
		\begin{equation}
			\|T_\Theta^{\mathrm{loc}}f\|_p
			\leq
			C_{n,D,p,\gamma}
			q'\|\Omega\|_q
			\|h\|_{\Delta_\gamma}\|f\|_p.
			\label{eq:6.18}
		\end{equation}
		
		Combining \eqref{eq:6.7}
		and \eqref{eq:6.18} yields
		\begin{equation}
			\|T_\Theta f\|_p
			\leq
			C_{n,D,p,\gamma}
			q'\|\Omega\|_q
			\|h\|_{\Delta_\gamma}\|f\|_p.
			\label{eq:6.19}
		\end{equation}
		
		By induction, $\mathcal{A}_D$
		holds, which proves
		Proposition \ref{prop:6.1}.
	\end{proof}
	\section{Proof of the main theorem}
	\label{sec:7}
	
	We now complete the proof of
	Theorem \ref{thm:1.1}.
	The passage from  $L^q$ estimates
	to the $L\log L$ endpoint will be based on
	Lemma 3 of Sato \cite{Sato2010}.
	
	\begin{lemma}[\cite{Sato2010}]
		\label{lem:7.1}
		Let $a>0$ and
		$F\in L^1(\mathbb{S}^{n-1})$.
		The following conditions are equivalent.
		
		\smallskip
		
		\noindent
		{\rm (i)}
		The function $F$ satisfies
		\begin{equation}
			\int_{\mathbb{S}^{n-1}}
			|F(\theta)|
			\bigl(\log(2+|F(\theta)|)\bigr)^a
			\,d\sigma(\theta)<\infty,\qquad\int_{\mathbb{S}^{n-1}}F\,d\sigma=0.
			\label{eq:7.1}
		\end{equation}
		
		\noindent
		{\rm (ii)}
		There exist functions
		$\{F_j\}_{j=1}^{\infty}$ on
		$\mathbb{S}^{n-1}$ and nonnegative
		numbers $\{b_j\}_{j=1}^{\infty}$ such that
		\begin{equation}
			F=\sum_{j=1}^{\infty}b_jF_j,\quad \int_{\mathbb{S}^{n-1}}F_j\,d\sigma=0,\quad \|F_j\|_{L^{1+1/j}}\leq1
			\label{eq:7.2}
		\end{equation}
		and
		\begin{equation}
			\sum_{j=1}^{\infty}j^ab_j<\infty.
			\label{eq:7.3}
		\end{equation}
	\end{lemma}
	
	We shall apply Lemma \ref{lem:7.1}
	with $a=1$. The  estimate
	for the coefficients $b_j$ is given
	in equation (3.2) of \cite{Sato2010}.

	\begin{proof}[Proof of Theorem \ref{thm:1.1}]
		Fix $n\geq2$, $d\geq1$,
		$1<p<\infty$,  $\gamma>1$, and let
		\(D=\max\{2,d\}\).
		
		Applying Lemma \ref{lem:7.1}
		with $a=1$, we obtain a
		decomposition
		\begin{equation}
			\Omega=\sum_{j=1}^{\infty}b_j\Omega_j,
			\label{eq:7.4}
		\end{equation}
		where $b_j\geq0$,
		\begin{equation}
			\int_{\mathbb{S}^{n-1}}\Omega_j\,d\sigma=0,
			\qquad
			\|\Omega_j\|_{L^{1+1/j}}\leq1,
			\label{eq:7.5}
		\end{equation}
		and, by the estimate
		(3.2) of \cite{Sato2010},
		\begin{equation}
			\sum_{j=1}^{\infty}j b_j
			\leq
			C_n\left(
			1+
			\int_{\mathbb{S}^{n-1}}
			|\Omega|\log(2+|\Omega|)\,d\sigma
			\right).
			\label{eq:7.6}
		\end{equation}
		
		For each $j\geq1$, choose \(q_j=\min\left\{
		\gamma,1+\frac1j
		\right\}\).
		Since $d\sigma$ is normalized,
		\eqref{eq:7.5} implies
		\begin{equation}
			\|\Omega_j\|_{L^{q_j}}\leq1.
			\label{eq:7.7}
		\end{equation}
		Furthermore,
		\begin{equation}
			q_j'
			=
			\frac{q_j}{q_j-1}
			\leq C_\gamma\,  j.
			\label{eq:7.8}
		\end{equation}
		
		Apply Proposition \ref{prop:6.1}
		with the polynomial pair $(P,0)$,
		the maximal degree $D$, and
		the angular function $\Omega_j$.
		We obtain
		\begin{align}
			\|T_{P,\Omega_j,h}\|_{L^p\to L^p}
			&\leq
			C_{n,D,p,\gamma}
			q_j'\|\Omega_j\|_{L^{q_j}}
			\|h\|_{\Delta_\gamma}
			\nonumber\\
			&\leq
			C_{n,D,p,\gamma}
			j\|h\|_{\Delta_\gamma}.
			\label{eq:7.9}
		\end{align}
		
		Consequently, by \eqref{eq:7.6} we have
		\begin{align}
			\left\|
			\sum_{j=1}^{\infty}
			b_jT_{P,\Omega_j,h}
			\right\|_{L^p\to L^p}
			&\leq
			C_{n,D,p,\gamma}
			\|h\|_{\Delta_\gamma}
			\sum_{j=1}^{\infty}j b_j
			\nonumber\\
			&\leq
			C_{n,D,p,\gamma}\,(1+\|\Omega\|_{L\log L})
			\|h\|_{\Delta_\gamma}.
			\label{eq:7.10}
		\end{align}
		This completes the proof.
	\end{proof}

	\bigskip
	
	\noindent
	\begin{minipage}{\textwidth}
		\small
		\setstretch{1.15}
		\raggedright
		
		\textsc{Laith Hawawsheh}\\
		School of Computing, German Jordanian University, Amman, Jordan\\
		\textit{Email:} \href{mailto:Laith.hawawsheh@gju.edu.jo}
		{\texttt{Laith.hawawsheh@gju.edu.jo}}
		
		\medskip
		
		\textsc{Ahmad Al-Salman}\\
		Department of Mathematics, Yarmouk University, Irbid, Jordan\\
		\textit{Email:} \href{mailto:alsalman@yu.edu.jo}
		{\texttt{alsalman@yu.edu.jo}}
		
		\medskip
		
		\textsc{Yibiao Pan}\\
		Department of Mathematics, University of Pittsburgh, USA\\
		\textit{Email:} \href{mailto:yibiao@pitt.edu}
		{\texttt{yibiao@pitt.edu}}
		
	\end{minipage}

	\end{document}